\documentclass[11pt]{amsart}
\usepackage[T1]{fontenc}
\usepackage{amsmath,amssymb,amsthm}
\usepackage[margin=1in]{geometry}
\usepackage{tikz}
\usetikzlibrary{arrows.meta,decorations.markings}
\usepackage{hyperref}
\hypersetup{colorlinks=true,linkcolor=blue,citecolor=blue,urlcolor=blue}

\newtheorem{theorem}{Theorem}[section]
\newtheorem{proposition}[theorem]{Proposition}
\newtheorem{corollary}[theorem]{Corollary}
\newtheorem{lemma}[theorem]{Lemma}
\theoremstyle{definition}

\theoremstyle{remark}
\newtheorem{remark}[theorem]{Remark}

\newcommand{\hyp}{\mathrm{hyp}}
\newcommand{\shyp}{\mathrm{shyp}}
\newcommand{\can}{\mathrm{can}}
\newcommand{\Fal}{\mathrm{Fal}}
\newcommand{\vol}{\mathrm{vol}}
\newcommand{\sys}{\mathrm{sys}}
\newcommand{\InjRad}{\mathrm{InjRad}}

\newcommand{\HK}{\mathrm{HK}}

\title[Arakelov invariants of modular curves]{Arakelov invariants of modular curves in large genus}
\author[Jay Jorgenson]{Jay Jorgenson\textsuperscript{$\ast$}}
\address{Department of Mathematics, The City College of New York, Convent Avenue at 138th Street,
New York, NY 10031, U.S.A.}
\email{jjorgenson@mindspring.com}
\author[J\"urg Kramer]{J\"urg Kramer\textsuperscript{$\dagger$}}
\address{Institut f\"ur Mathematik, Humboldt-Universit\"at zu Berlin, Unter den Linden 6,
D-10099 Berlin, Germany}
\email{kramer@math.hu-berlin.de}
\author{Lejla Smajlovi\'c}
\address{Department of Mathematics and Computer Sciences, University of Sarajevo, Zmaja od Bosne 35,
71 000 Sarajevo, Bosnia and Herzegovina}
\email{lejlas@pmf.unsa.ba}
\author{Polyxeni Spilioti}
\address{Fakult\"at f\"ur Mathematik und Informatik, FernUniversit\"at in Hagen, Universit\"atsstra\ss e 11,
58097 Hagen, Germany}
\email{polyxeni.spilioti@fernuni-hagen.de}

\date{\today}

\begin{document}

\begin{abstract}
We study the asymptotic behaviour in the genus $g$ of the main Arakelov invariants of the modular curves 
$X_0(N)$, and determine them to second order. For all $N$ prime to $6$, we determine the arithmetic 
self-intersection of the relative dualizing sheaf of the minimal regular model up to an error $O(g^{3/4+
\epsilon})$, and for squarefree such $N$, we determine the Faltings height of the Jacobian $J_0(N)$ up 
to an error $O(g^{1-1/64+\epsilon})$. Previously, only the leading terms of order $g\log N$ were known. 
Next, we show that the Zhang--Kawazumi invariant of a hyperbolic Riemann surface satisfies $\phi_
{\mathrm{ZK}}(X)=g+o(g)$, deterministically and probabilistically, including for Benjamini--Schramm 
convergent sequences and for Weil--Petersson random surfaces, with power-savings for $X_0(N)$, 
$X(N)$, and congruence towers of Shimura curves. Combining these results, we obtain for squarefree 
$N$ prime to $6$, the height of the canonical Gross--Schoen cycle of $X_0(N)$ in the form $\frac52g
\log N-g\sum_{p\mid N}\frac{\log p}{p+1}+(48\zeta_{\mathbb Q}'(-1)-3)g+O(g^{1-1/28})$. In particular, 
it is positive for large $N$, as predicted by the arithmetic standard conjectures, and we obtain an effective 
Bogomolov bound with explicit second-order terms.
\end{abstract}

\maketitle
{\renewcommand{\thefootnote}{\fnsymbol{footnote}}%
\footnotetext[1]{J.J.\ acknowledges grant support from PSC-CUNY Awards 67415-00 55 and 68462-00 56, 
which are jointly funded by the Professional Staff Congress and The City University of New York.}}
{\renewcommand{\thefootnote}{\fnsymbol{footnote}}%
\footnotetext[2]{J.K.\ acknowledges funding by the Deutsche Forschungsgemeinschaft (DFG, German Research 
Foundation) under Germany's Excellence Strategy -- The Berlin Mathematics Research Center MATH+ (EXC-2046/2, 
project ID: 390685689).}}

\section{Introduction and statement of results}\label{sec:intro}

\subsection{Arakelov invariants of curves}
Let $X$ be a smooth projective curve of genus $g\ge2$ over a number field $K$ with a semistable
regular model $\mathcal X/\mathcal O_K$. Arakelov theory attaches to $X$ several global
invariants, among them the stable Faltings height $h_\Fal(J_X)$ of its Jacobian, the
self-intersection $\overline\omega^2$ of the relative dualizing sheaf with its Arakelov metric, its
admissible version $\overline\omega_a^2$, and the height $\langle\Delta_\xi,\Delta_\xi\rangle$ of the
canonical Gross--Schoen cycle. Three formulas relate these invariants to each other and to local
data as follows.
\begin{enumerate}
\item The arithmetic Noether formula \cite{Fal84,MB89} expresses the Faltings height through
$\overline\omega^2$, the numbers of singular points of the special fibres, and Faltings's delta
function $\delta_\Fal$.
\item The formula of \cite{Zha93} expresses the admissible self-intersection $\overline\omega_a^2$ in terms of
$\overline\omega^2$ and invariants of the reduction graphs.
\item The formula of \cite{Zha10} expresses the height of the Gross--Schoen cycle in terms of
$\overline\omega_a^2$ and the invariants $\phi$ at all places.
\end{enumerate}
The arithmetic Noether formula \cite[Thm.~6]{Fal84}, \cite{MB89} reads
\begin{equation}\label{eq:noether-general}
12\,[K:\mathbb Q]\,h_\Fal(J_X)=\overline\omega^2_{\mathcal X/\mathcal O_K}
+\sum_v\delta_v\log\mathrm Nv+\sum_{\sigma:K\to\mathbb C}\delta_\Fal(X_\sigma)-4g\,[K:\mathbb Q]\log2\pi ,
\end{equation}
where $v$ runs over the finite places of $K$, $\mathrm Nv$ is the norm of $v$, $\delta_v$ is the
number of singular points of the geometric special fibre of $\mathcal X$ at $v$, $\sigma$ runs over
the complex embeddings of $K$, and $\delta_\Fal$ is Faltings's delta function.

The admissible self-intersection is given by
\begin{equation}\label{eq:zhang-adm-intro}
\overline\omega_a^2=\overline\omega^2_{\mathcal X/\mathcal O_K}-\sum_v\varepsilon(\Gamma_v)\log\mathrm Nv
\end{equation}
\cite{Zha93}, where $v$ runs over the finite places of $K$, $\Gamma_v$ is the reduction graph of
$\mathcal X$ at $v$, a metrized graph whose vertices carry the genera of the components of the special
fibre, and $\varepsilon(\Gamma_v)$ is an invariant of $\Gamma_v$ defined through its admissible
measure \cite[\S4]{Zha93}. In particular $\overline\omega_a^2=\overline\omega^2_{\mathcal X/\mathcal O_K}$
when $\mathcal X$ has good reduction everywhere.

The height of the canonical Gross--Schoen cycle is given by
\begin{equation}\label{eq:zhang-intro}
\langle\Delta_\xi,\Delta_\xi\rangle=\frac{2g+1}{2g-2}\,\overline\omega_a^2-\sum_v\phi(X_v)\log\mathrm Nv
\end{equation}
\cite{Zha10}, where $v$ now runs over all places of $K$, with $\log\mathrm Nv$ replaced by $1$ for real
places and by $2$ for complex places. At a finite place, $\phi(X_v)=\phi(\Gamma_v)$ is a further
invariant of the reduction graph, and at an archimedean place, $\phi(X_v)=\phi_{\mathrm{ZK}}(X_v)$ is
the Zhang--Kawazumi invariant \cite{Kaw08,Zha10} of the Riemann surface $X_v(\mathbb C)$. The height
$\langle\Delta_\xi,\Delta_\xi\rangle$ is conjectured to be non-negative, as a consequence of the
arithmetic standard conjectures \cite[Conj.~1.4.1]{Zha10}. Non-negativity implies the Bogomolov
conjecture for $X$ with an explicit bound, and it holds trivially for hyperelliptic curves, where
the cycle vanishes. The Bogomolov conjecture for curves itself was proved in \cite{Ull98}, see also
\cite{Zha98}, and uniform versions were obtained in \cite{DGH21,Kuh21}.

For the modular curves $X_0(N)$, the self-intersection $\overline\omega^2$ is in turn given by an exact
formula of \cite{AU97,DM}. It decomposes $\overline\omega^2$ into an analytic part, given by the
canonical Green's function at the cusps $0$ and $\infty$, a geometric part, coming from the vertical
divisors at the primes dividing $N$, and a height term, which vanishes when there are no elliptic
fixed points, see Proposition~\ref{prop:DM}. We evaluate this formula to second order.

For the modular curves, the leading asymptotics of $\overline\omega^2$ and of the Faltings height
are known, see Section~\ref{sec:intro-heights} below, and also \cite{BBC} for $X_0(p^2)$,
\cite{Mayer} for $X_1(N)$, \cite{GvP} for $X(N)$, and \cite{MvP} for the analytic part of
$\overline\omega^2_{\mathcal X_0(N)}$ for all $N$. In all these results the terms of order $g$
remained undetermined, and nothing was known about $\phi_{\mathrm{ZK}}$ or
$\langle\Delta_\xi,\Delta_\xi\rangle$ for modular curves of large genus.

In the companion paper \cite{JKSS} we proved that $\delta_\Fal(X)=Ag+o(g)$ for families of compact
hyperbolic Riemann surfaces with a uniform spectral gap, a lower bound on the systole and
Benjamini--Schramm convergence, where
\begin{equation}\label{eq:A}
A=-48\zeta_{\mathbb Q}'(-1)-8\log\pi+2\log2+4 ,
\end{equation}
and that this holds with a power saving for the modular curves. In the present paper we determine
all the local invariants above to order $g$ for the curves $X_0(N)$, and obtain all the global
invariants to second order.

\subsection{Faltings heights and the self-intersection number}\label{sec:intro-heights}
Throughout, $N$ is a natural number with $(N,6)=1$, and $g$ is the genus of $X_0(N)$. We write
$\mathcal X_0(N)$ for the minimal regular model of $X_0(N)$ over $\mathbb Z$. If $N$ is squarefree,
it is semistable, and we write $\delta_p$ for the number of singular points in its special fibre over
$\mathbb F_p$.

For squarefree $N$ with $(N,6)=1$, it was proved in \cite{AU97,MU98} that
\begin{equation}\label{eq:omega-leading}
\overline\omega^2_{\mathcal X_0(N)}=3g\log N+o(g\log N),
\end{equation}
and, together with $\delta_\Fal(X_0(N))=O(g)$, in \cite[Thm.~6.2]{JK2009} that
\begin{equation}\label{eq:height-leading}
h_\Fal(J_0(N))=\frac g3\log N+o(g\log N).
\end{equation}
The asymptotic for $\overline\omega^2_{\mathcal X_0(N)}$ was extended to all $N$ prime to $6$ in
\cite{DM}, again with an error term $o(g\log N)$. We improve these asymptotic results by
determining the next two terms, with power-saving error terms. Our first result concerns the
self-intersection $\overline\omega^2_{\mathcal X_0(N)}$ for all $N$ prime to $6$.

\begin{theorem}\label{thm:main-omega}
For every $\epsilon>0$,
\[
\overline\omega^2_{\mathcal X_0(N)}=3g\log N-2g\sum_{p^n\parallel N}\frac{p+3-4p^{1-n}}{p^2-1}\,\log p
+\big(48\zeta_{\mathbb Q}'(-1)-2\big)\,g+O_\epsilon\big(g^{3/4+\epsilon}\big),
\]
where the sum runs over the prime powers $p^n$ exactly dividing $N$. In particular, if $N$ is
squarefree, then
\[
\overline\omega^2_{\mathcal X_0(N)}=3g\log N-2g\sum_{p\mid N}\frac{\log p}{p+1}
+\big(48\zeta_{\mathbb Q}'(-1)-2\big)\,g+O_\epsilon\big(g^{3/4+\epsilon}\big).
\]
\end{theorem}

Combined with the arithmetic Noether formula and \cite{JKSS}, Theorem~\ref{thm:main-omega} gives the
Faltings height.

\begin{theorem}\label{thm:main-height}
Let $N$ be squarefree with $(N,6)=1$, and let $\epsilon>0$.
\begin{enumerate}
\item The archimedean contribution to the Faltings height is determined up to a power saving,
namely
\[
12\,h_\Fal(J_0(N))-\overline\omega^2_{\mathcal X_0(N)}-\sum_{p\mid N}\delta_p\log p
=B\,g+O_\epsilon\big(g^{1-1/64+\epsilon}\big),
\]
where
\[
B=A-4\log2\pi=-48\zeta_{\mathbb Q}'(-1)-12\log\pi-2\log2+4 .
\]
\item The Faltings height of $J_0(N)$ satisfies
\[
h_\Fal(J_0(N))=\frac g3\sum_{p\mid N}\frac{p}{p+1}\,\log p
+\Big(\frac16-\log\pi-\frac{\log2}6\Big)\,g+O_\epsilon\big(g^{1-1/64+\epsilon}\big).
\]
\end{enumerate}
\end{theorem}

Since $\sum_{p\mid N}\frac{\log p}p=O(\log\log N)$, Theorems~\ref{thm:main-omega}
and~\ref{thm:main-height} give in particular
\[
\overline\omega^2_{\mathcal X_0(N)}=3g\log N+O(g\log\log N),\qquad
h_\Fal(J_0(N))=\frac g3\log N+O(g\log\log N),
\]
the first for all $N$ prime to $6$ and the second for squarefree such $N$. More precisely, they
determine the terms of order between $g$ and $g\log\log N$ exactly, namely the arithmetic sums over
the primes dividing $N$ and the terms of order $g$ with explicit constants, with power-saving error
terms.

\subsection{The Zhang--Kawazumi invariant and the Gross--Schoen cycle}
The archimedean contribution to the height of the Gross--Schoen cycle is the Zhang--Kawazumi
invariant. Its asymptotic behaviour in large genus has not been studied previously. We prove the following result in
the generality of \cite{JKSS}.

\begin{theorem}\label{thm:main-phi}
For every sequence of compact hyperbolic Riemann surfaces satisfying the hypotheses of
\cite[Thm.~1.1]{JKSS}, in particular for the modular curves $X_0(N)$ and $X(N)$ and for congruence
towers of Shimura curves,
\[
\phi_{\mathrm{ZK}}(X)=g+o(g).
\]
For Weil--Petersson random surfaces of genus $g$, and for uniformly random covers of degree $n$ of a
fixed compact hyperbolic surface, $\phi_{\mathrm{ZK}}(X)/g\to1$ in probability as $g\to\infty$. For the
modular curves $X_0(N)$, with $N$ arbitrary, and $X(N)$, and for principal congruence towers $X_N$ of
compact Shimura curves, the asymptotic holds with a power saving,
\[
\phi_{\mathrm{ZK}}(X_0(N))=g+O\big(g^{1-1/28}\big),\qquad \phi_{\mathrm{ZK}}(X(N))=g+O\big(g^{1-1/32}\big),
\qquad \phi_{\mathrm{ZK}}(X_N)=g+O\big(g^{1-1/13}\big).
\]
\end{theorem}

Theorem~\ref{thm:main-phi} should be compared with the uniform bounds known for all compact Riemann
surfaces $X$ of genus $g\ge2$. It was recently shown in \cite[Thm.~1.1]{Wil26} that
\[
\phi_{\mathrm{ZK}}(X)>\frac{g(g+2)-(2g+1)H_g}{g-1}\ge g-2\log g\qquad(g\ge3),
\]
where $H_g=\sum_{k=1}^g1/k$ is the $g$-th harmonic number. Theorem~\ref{thm:main-phi} shows that
this lower bound is asymptotically sharp, since the families of Theorem~\ref{thm:main-phi} attain the
coefficient $1$ of $g$. For instance,
\[
-2\log g<\phi_{\mathrm{ZK}}(X_0(N))-g=O\big(g^{1-1/28}\big).
\]
In the other direction, the best known upper bound in the literature is the uniform bound of
\cite[Thm.~1.13]{YYZ26}, which gives $\phi_{\mathrm{ZK}}(X)\le10^6g^5$ when the systole of $X$ is
bounded below, see Remark~\ref{rem:YYZ}. Theorem~\ref{thm:main-phi} shows that in the families
considered here the true size is $g$.

Combining Theorems~\ref{thm:main-omega} and~\ref{thm:main-phi} with the invariants of the reduction
graphs of $\mathcal X_0(N)$, which are dipole graphs whose invariants we compute to order $g$ in
Section~\ref{sec:GS}, we obtain the height of the Gross--Schoen cycle.

\begin{theorem}\label{thm:main-GS}
Let $N$ be squarefree with $(N,6)=1$. Then the height of the canonical Gross--Schoen cycle of
$X_0(N)$ satisfies
\[
\langle\Delta_\xi,\Delta_\xi\rangle=\frac52\,g\log N-g\sum_{p\mid N}\frac{\log p}{p+1}
+\big(48\zeta_{\mathbb Q}'(-1)-3\big)\,g+O\big(g^{1-1/28}\big).
\]
In particular $\langle\Delta_\xi,\Delta_\xi\rangle>0$ for all sufficiently large $N$.
\end{theorem}

It is known that the height of the Gross--Schoen cycle satisfies a Northcott-type property on the
moduli space of curves, and hence is positive for curves of large height outside a proper Zariski
closed subset of the moduli space \cite{GZ24}. Theorem~\ref{thm:main-GS} gives positivity, with an
explicit asymptotic, for an explicit infinite family of non-hyperelliptic curves, without any
condition of this kind. Its leading term requires only leading-order information, whereas the
second-order terms require Theorems~\ref{thm:main-omega} and~\ref{thm:main-phi}. The admissible
self-intersection $\overline\omega_a^2$ is obtained along the way, and the theorem of \cite{Zha93}
gives the following effective Bogomolov bound for the essential minimum $e'(X_0(N))$ of the
Néron--Tate height on $X_0(N)$, embedded in its Jacobian by $x\mapsto x-\xi$, with the height
normalized by the theta divisor.

\begin{corollary}\label{cor:main-bogomolov}
Let $N$ be squarefree with $(N,6)=1$, and put $\Sigma'=\sum_{p\mid N}\frac{\log p}{p+1}$. Then
\[
\frac13\log N-\frac16\,\Sigma'+6\zeta_{\mathbb Q}'(-1)-\frac14+o(1)\le e'(X_0(N))
\le\frac23\log N-\frac13\,\Sigma'+12\zeta_{\mathbb Q}'(-1)-\frac12+o(1).
\]
\end{corollary}

For an arbitrary curve $C$ of genus $g\ge2$ over a number field, the lower bound of \cite{Wil26}
together with the inequality $\overline\omega_a^2\ge\frac{g-1}{2g+1}\phi(C)$ of \cite{Wil22} gives the
uniform bound $e'(C)\ge\frac1{16}+O(\frac{\log g}g)$ \cite[Cor.~1.3]{Wil26}. For the curves
$X_0(N)$, Corollary~\ref{cor:main-bogomolov} is asymptotically much better, since its lower bound
$\frac13\log N+O(\log\log N)$ tends to infinity with $N$. By Theorem~\ref{thm:main-phi}, the
archimedean invariants alone cannot give more than the constant $\frac1{16}$ for these curves, so
the improvement comes from the finite places, see Remark~\ref{rem:uniform-bogomolov}.

\subsection{Green's function bounds}
The study of Arakelov invariants through hyperbolic geometry, and in particular through hyperbolic
heat kernels, goes back to \cite{JK06a}, and for canonical Green's functions to \cite{JK06}. The
analytic part of $\overline\omega^2_{\mathcal X_0(N)}$ is the canonical Green's function at the
cusps $0$ and $\infty$. We use an identity for this Green's function at two cusps of a cofinite
Fuchsian group, Proposition~\ref{prop:A-green}, which is contained in \cite{AryAbh,Maj,MvP}. It
involves scattering constants, the Selberg constant, the Kronecker limit functions at the elliptic
fixed points, two terms depending only on the volume and the genus, and an energy constant
$C_\hyp$. In \cite{AryAbh,MvP} the energy
constant is bounded by $O(g)$, and this bound enters $\overline\omega^2$ with size $O(g)$. We prove
the following bound.

\begin{theorem}\label{thm:main-energy}
Let $\Gamma=\Gamma_0(N)$ with $N$ arbitrary. For every $\epsilon>0$,
\[
0\le C_\hyp\le C_\epsilon\,g\,N^{-1/4+\epsilon}.
\]
\end{theorem}

For cocompact groups, $C_\hyp$ is $4\pi$ times the energy term $I(X)$ of \cite{JKSS}, and the proof
follows the argument for $I(X)$ given there. The contributions of the elliptic fixed points are
evaluated exactly in Lemma~\ref{lem:kronecker-elliptic}, using that the relevant points are CM points
of discriminant $-4$ or $-3$, of class number one. The geometric part of
$\overline\omega^2_{\mathcal X_0(N)}$ is the exact formula of \cite{DM}, which we expand to order $g$
in Lemma~\ref{lem:geo}. For the Zhang--Kawazumi invariant we write $\phi_{\mathrm{ZK}}$ as an
integral of the canonical Green's function against the square of the Bergman kernel of holomorphic
$1$-forms, and compare it in mean with the hyperbolic plane, using an extremal property of the
Bergman kernel from \cite{JKSS}. Finally, we determine the archimedean contribution to the stable
Faltings heights of $J_1(N)$ and $J(N)$ up to a power saving, see Theorem~\ref{thm:noether-stable}.

\subsection{Outline of the paper}
In Section~\ref{sec:background} we recall the background on hyperbolic Riemann surfaces, on the
modular curves $X_0(N)$, on Faltings's delta function and on the Arakelov theory of $X_0(N)$, and
we prove the lemmas on the geometric part of $\overline\omega^2$ and on the Kronecker limit
functions at the elliptic fixed points. In Section~\ref{sec:green} we prove the identity for the
canonical Green's function and Theorem~\ref{thm:main-energy}. In Section~\ref{sec:omega} we prove
Theorems~\ref{thm:main-omega} and~\ref{thm:main-height}, and treat $X_1(N)$ and $X(N)$. In
Section~\ref{sec:phi} we prove the asymptotic $\phi_{\mathrm{ZK}}=g+o(g)$ of
Theorem~\ref{thm:main-phi} for Benjamini--Schramm families, and in Section~\ref{sec:phi-power} we
prove the power savings for $X_0(N)$, $X(N)$ and Shimura curves.
In Section~\ref{sec:GS} we compute the invariants of the reduction graphs and prove
Theorem~\ref{thm:main-GS} and Corollary~\ref{cor:main-bogomolov}.

\section{Background material}\label{sec:background}

\subsection{Hyperbolic Riemann surfaces and the canonical measure}\label{sec:bg-hyperbolic}
Let $\Gamma\subset\mathrm{PSL}_2(\mathbb R)$ be a Fuchsian group of the first kind, let
$Y=\Gamma\backslash\mathbb H$ with its hyperbolic metric, hyperbolic measure $\mu_\hyp$ and volume
$\vol(Y)$, and let $X$ be the compact Riemann surface obtained by adding the cusps, of genus
$g\ge1$. We put $\mu_\shyp=\mu_\hyp/\vol(Y)$. Holomorphic $1$-forms on $X$ correspond to cusp forms
of weight two for $\Gamma$. If $f_1,\dots,f_g$ is an orthonormal basis of the space of these cusp
forms with respect to the Petersson inner product, the canonical (Arakelov) measure is
\[
\mu_\can=\frac1g\,\mathcal B\,\mu_\hyp,\qquad\mathcal B(z)=\sum_{j=1}^g|f_j(z)|^2\,\mathrm{Im}(z)^2 ,
\]
and we put
\[
q=\frac{\mu_\can}{\mu_\shyp},\qquad\rho=q-1,\qquad\text{so that}\qquad\int_Y\rho\,\mu_\shyp=0 .
\]
The function $\mathcal B$ is the Bergman kernel of weight two on the diagonal. By
\cite[Lemma~3.4]{JKSS},
\begin{equation}\label{eq:B-sup}
\mathcal B(z)=\sup\big\{|f(z)|^2\,\mathrm{Im}(z)^2\ :\ f\ \text{a cusp form of weight two for $\Gamma$ with }
\|f\|=1\big\},
\end{equation}
where $\|f\|$ is the Petersson norm, given by $\|f\|^2=\int_X|f(w)|^2\,\mathrm{Im}(w)^2\,\mu_\hyp(w)$. For every $z$ the supremum is attained. Indeed, fix $z\in Y$,
and consider the cusp form in the variable $w\in\mathbb H$ given by
\[
f_z(w)=\mathcal B(z)^{-1/2}\,\mathrm{Im}(z)\sum_{j=1}^g\overline{f_j(z)}\,f_j(w).
\]
Its Petersson norm, as a function of $w$ on $X$, is given by
\[
\|f_z\|^2=\mathcal B(z)^{-1}\,\mathrm{Im}(z)^2\sum_{j=1}^g|f_j(z)|^2=1,
\]
by the orthonormality of the $f_j$, and at $w=z$
\[
|f_z(z)|^2\,\mathrm{Im}(z)^2=\mathcal B(z)^{-1}\,\mathrm{Im}(z)^4\Big(\sum_{j=1}^g|f_j(z)|^2\Big)^2
=\mathcal B(z).
\]
This extremal form depends on the point $z$, and for $w\ne z$ one only has
$|f_z(w)|^2\,\mathrm{Im}(w)^2\le\mathcal B(w)$, by the Cauchy--Schwarz inequality. Up to complex
conjugation, the coefficient vector of $f_z$ spans the line $[f_1(z):\dots:f_g(z)]$, which is the image
of $z$ under the canonical map $\kappa\colon X\to\mathbb P^{g-1}$. This point of view is used in
Remark~\ref{rem:phi-kernel}.

The following bound is the sub-mean-value argument of
\cite[Lemma~3.6]{JKSS}, applied on $Y$.

\begin{lemma}\label{lem:bergman-Y}
Let $z\in Y$ and $R>0$ be such that the hyperbolic ball of radius $R$ about a lift of $z$ maps
injectively to $Y$ and contains no elliptic fixed point. Then
\[
q(z)\le\frac{\vol(Y)}{4\pi g}\coth^2\Big(\frac R2\Big).
\]
\end{lemma}

\begin{proof}
For $f$ of Petersson norm one, $f(\zeta)\,d\zeta$ restricted to the embedded ball is a
holomorphic $1$-form of $L^2$-norm at most one on a hyperbolic disc of radius $R$. The argument of
\cite[Lemma~3.6]{JKSS} gives $|f(z)|^2\mathrm{Im}(z)^2\le1/(4\pi\tanh^2(R/2))$. Taking the supremum
over $f$ and using $q=(\vol(Y)/g)\mathcal B$ gives the claim.
\end{proof}

\subsection{The modular curves \texorpdfstring{$X_0(N)$}{X0(N)} and \texorpdfstring{$X(N)$}{X(N)}}\label{sec:bg-modular}
For $\Gamma=\Gamma_0(N)$ we write $Y_0(N)=\Gamma_0(N)\backslash\mathbb H$, and for the principal congruence
subgroup $\Gamma(N)$, $N\ge3$, we write $Y(N)=\Gamma(N)\backslash\mathbb H$. The number $n_\Gamma$ of
cusps and elliptic fixed points satisfies $n_\Gamma=O_\epsilon(N^{1/2+\epsilon})$, and
$\vol(Y_0(N))\ge\frac\pi3N$, see \cite[Ch.~1]{Shi71} and \cite[\S6.3]{JKSS}. The spectrum of the
hyperbolic Laplacian on the orthogonal complement of the constants in $L^2(Y_0(N))$ is contained in
$[\frac{975}{4096},\infty)$, by the bound of \cite{KS2003} for the discrete spectrum and since the
continuous spectrum is $[\frac14,\infty)$.

For $Y=Y_0(N)$ or $Y=Y(N)$ and $R>0$, let $Y_R$ be the set of $z\in Y$ such that the hyperbolic ball
of radius $R$ about a lift of $z$ maps injectively to $Y$ and contains no elliptic fixed point.
In other words, $Y_R$ is the $R$-thick part of $Y$, consisting of the points around which $Y$ looks
like the hyperbolic plane up to distance $R$, and $Y\setminus Y_R$ is the corresponding thin part,
which consists of neighbourhoods of the cusps, of the elliptic fixed points, and of the short closed
geodesics.

\begin{lemma}\label{lem:thin-Y}
Let $Y=Y_0(N)$ or $Y=Y(N)$, let $R\ge1$, and let $Y_R\subseteq Y$ be as above, where $\mu_\shyp$ is
normalized to have total mass one.
\begin{enumerate}
\item If $Y=Y_0(N)$, then for every $\epsilon>0$,
\[
\mu_\shyp\big(Y\setminus Y_R\big)\le C_\epsilon\Big(N^{-1/2+\epsilon}e^R+N^{-1+\epsilon}R\,e^{(3+2\epsilon)R}\Big).
\]
\item If $Y=Y(N)$ with $N\ge3$, and $R\le2\log N-C$ for a suitable absolute constant $C$, then
\[
\mu_\shyp\big(Y\setminus Y_R\big)\le\frac3\pi\cdot\frac{e^R}N.
\]
\end{enumerate}
In particular, for fixed $R$ and every $\epsilon>0$, we have that
\[
\mu_\shyp\big(Y_0(N)\setminus Y_0(N)_R\big)=O_{R,\epsilon}\big(N^{-1/2+\epsilon}\big)
\qquad\text{and}\qquad
\mu_\shyp\big(Y(N)\setminus Y(N)_R\big)=O_R\big(N^{-1}\big)
\]
as $N\to\infty$.
\end{lemma}

\begin{proof}
For part (1), a point of $Y_0(N)\setminus Y_R$ lies in a cusp region bounded by a horocycle of length
$2\sinh R$, within distance $R+1$ of an elliptic fixed point, or within distance $R+2$ of a closed
geodesic of length at most $2R$, see \cite[Lemma~6.1(4)]{JKSS}. These regions have hyperbolic area
$O(e^R)$, $O(e^R)$ and $O(Re^R)$, respectively. There are $n_\Gamma=O_\epsilon(N^{1/2+\epsilon})$ cusps and
elliptic fixed points, and by \cite[Lemma~7.4]{JKSS}, which rests on the count of conjugacy classes of
bounded trace in \cite{Hux90}, there are $O_\epsilon(N^\epsilon e^{(2+2\epsilon)R})$ closed geodesics of
length at most $2R$. Hence the hyperbolic area of $Y_0(N)\setminus Y_R$ is
\[
\mu_\hyp\big(Y_0(N)\setminus Y_R\big)\le C_\epsilon\Big(N^{1/2+\epsilon}e^R+N^\epsilon R\,e^{(3+2\epsilon)R}\Big).
\]
Since $\mu_\shyp=\mu_\hyp/\vol(Y_0(N))$ has total mass one and $\vol(Y_0(N))\ge\frac\pi3N$, dividing by
$\vol(Y_0(N))$ gives the claim.

For part (2), let $\gamma\in\Gamma(N)$ be hyperbolic. Writing $\gamma=1+NA$ with an integral matrix $A$,
the condition $\det\gamma=1$ gives $\mathrm{tr}\,A=-N\det A$, hence $\mathrm{tr}\,\gamma\equiv2\bmod N^2$ and
$|\mathrm{tr}\,\gamma|\ge N^2-2$. Its translation length is therefore at least
$2\,\mathrm{arccosh}((N^2-2)/2)\ge4\log N-2C$. Since $\Gamma(N)$ has no elliptic elements for $N\ge3$,
a point $z\in Y(N)$ with $\InjRad(z)<R\le2\log N-C$ is moved a distance less than $2R$ by a parabolic
element $\gamma$, fixing a cusp $a$. In coordinates $y_a$ at $a$ given by an element of
$\mathrm{SL}_2(\mathbb Z)$, $\gamma$ is a translation by a non-zero multiple of $N$, so that
$d(z,\gamma z)\ge2\,\mathrm{arcsinh}(N/(2y_a(z)))$, and hence $y_a(z)>N/(2\sinh R)$. The set of such points
near $a$, modulo the stabilizer of $a$, has hyperbolic area $\int_{N/(2\sinh R)}^\infty N\,dy/y^2=2\sinh R$.
There are $p_\Gamma=\frac3{\pi N}\vol(Y(N))$ cusps, so the hyperbolic area of $Y(N)\setminus Y(N)_R$ is at
most $\frac3{\pi N}\vol(Y(N))\,e^R$. Dividing by $\vol(Y(N))$, since $\mu_\shyp$ has total mass one, gives
the claim.
\end{proof}

\subsection{Faltings's delta function of modular curves}\label{sec:bg-delta}
We use the following results of \cite{JKSS}. The compactified modular curves are equipped with
the hyperbolic metrics that uniformize them as compact Riemann surfaces.

\begin{theorem}[{\cite[Thms.~1.4 and 6.9, Cor.~7.6]{JKSS}}]\label{thm:delta-modular}
Let $N$ be a natural number, let $\epsilon>0$, and let $g$ denote the genus of the curve in question.
Then
\[
\delta_\Fal(X_0(N))=A\,g+O_\epsilon\big(g^{1-1/64+\epsilon}\big),\qquad
\delta_\Fal(X(N))=A\,g+O_\epsilon\big(g^{1-1/66+\epsilon}\big).
\]
Moreover, for every congruence subgroup $\Gamma\subseteq\Gamma_0(N)$, with compactified modular curve
$X_\Gamma$,
\[
\delta_\Fal(X_\Gamma)=A\,g+O_\epsilon\big(g\,N^{-1/64+\epsilon}\big),
\]
where the implied constant depends only on $\epsilon$.
\end{theorem}

Theorem~\ref{thm:delta-modular} improves the previously best known result for modular curves, namely
the bound $\delta_\Fal(X_0(N))=O(g)$ of \cite[Thm.~5.6]{JK2009}, see also \cite[Rem.~5.8]{JK2009} for
$X_1(N)$ and $X(N)$. It determines the leading term $A\,g$, with an explicit constant $A$, and the
error term is a power saving.

\subsection{Arakelov theory of \texorpdfstring{$X_0(N)$}{X0(N)}}\label{sec:bg-arakelov}
Let $(N,6)=1$. We use the multiplicative functions $d$, $\varepsilon_2$, $\varepsilon_3$ and
$\varepsilon_\infty$ given on prime powers by
\[
d(p^n)=p^{n-1}(p+1),\qquad
\varepsilon_2(p^n)=1+\Big(\frac{-1}p\Big),\qquad
\varepsilon_3(p^n)=1+\Big(\frac{-3}p\Big),
\]
and $\varepsilon_\infty(p^n)=p^{n/2-1}(p+1)$ for $n$ even, $\varepsilon_\infty(p^n)=2p^{(n-1)/2}$ for
$n$ odd. Then $\Gamma_0(N)$ has $\varepsilon_2(N)$ elliptic fixed points of order $2$,
$\varepsilon_3(N)$ of order $3$, and $p_\Gamma=\varepsilon_\infty(N)$ cusps, and
\begin{equation}\label{eq:genus-family}
12(g-1)=d(N)-3\varepsilon_2(N)-4\varepsilon_3(N)-6\varepsilon_\infty(N),\qquad
\vol(Y_0(N))=\frac\pi3\,d(N),
\end{equation}
see \cite[Ch.~1]{Shi71}. We have $\varepsilon_2(N),\varepsilon_3(N)\le2^{\omega(N)}$ and
$\varepsilon_\infty(N)\le\tau(N)\sqrt N$, where $\tau(N)$ is the number of divisors of $N$, so
\begin{equation}\label{eq:vol-family}
\vol(Y_0(N))=4\pi(g-1)+O_\epsilon\big(N^{1/2+\epsilon}\big),\qquad g\ge\frac N{13}
\quad\text{for $N$ large}.
\end{equation}

Let $H_0$ and $H_\infty$ be the sections of $\mathcal X_0(N)$ given by the cusps $0$ and $\infty$ (meaning the horizontal divisors of $\mathcal X_0(N)$ given by the cusps).
They meet the special fibres in different components, so $\langle H_0, H_\infty\rangle$ is purely archimedean.

We use the canonical Green's function $\mathcal G_\can$ of $X_0(N)$ normalized as in
\cite{MvP,Maj}, so that it is the \emph{unique} function with the following properties: $\mathcal G_\can(z,w)+\log|z-w|^2$ is bounded near the diagonal, $\frac{1}{\pi i } \partial_w\overline{\partial}_w G_\can(z,\cdot )=2\delta_z-\mu_\can$ (as currents on $X_0(N)$) and its integral with respect to $\mu_\can$ is zero. Then $\langle H_0, H_\infty\rangle=\frac12\mathcal G_\can(0,\infty)$, see \cite[(1)]{Maj}. This is the normalization for
which $2g(1-g)\mathcal G_\can(0,\infty)=2g\log N+o(g\log N)$ in \cite[Thm.~1.2]{MvP}, in accordance with \cite{AU97,MU98}.

\begin{proposition}[{\cite[Prop.~4.4, (18), (19)]{DM}}]\label{prop:DM}
Let $N>1$ with $(N,6)=1$ and $N\notin\{5,7,13,25\}$. Then
\begin{equation}\label{eq:omega-exact}
\overline\omega^2_{\mathcal X_0(N)}=\Omega_{\mathrm{an}}(N)+\Omega_{\mathrm{geo}}(N)+\Omega_{\mathrm{ht}}(N),
\end{equation}
where the three terms are as follows.
\begin{enumerate}
\item The analytic part is $\Omega_{\mathrm{an}}(N)=2g(1-g)\,\mathcal G_\can(0,\infty)$.
\item The geometric part is
\[
\Omega_{\mathrm{geo}}(N)=\sum_{p^n\parallel N}\Big(n\,g+\frac{f(p,n,M)}{12\,d(N)(p-1)}\Big)\log p,
\]
where $M=N/p^n$ and $f(p,n,M)$ is the explicit polynomial expression of \cite[Sect.~4.4]{DM},
recalled in the proof of Lemma~\ref{lem:geo} below.
\item The height term $\Omega_{\mathrm{ht}}(N)$ vanishes if
$\varepsilon_2(N)=\varepsilon_3(N)=0$, and in general
\[
\Omega_{\mathrm{ht}}(N)=O\big(\tau(N)^2\log N\big).
\]
\end{enumerate}
\end{proposition}

The geometric part arises from the vertical divisors $V_0,V_\infty$ supported on the special fibres
of $\mathcal X_0(N)$, computed in \cite{DM} from the intersection matrices of the regular models of
\cite{Edi90}. The height term is defined as follows, see \cite[\S4]{DM}. For $m\in\{0,\infty\}$, let $H_m$ be the
horizontal divisor of $\mathcal X_0(N)$ given by the cusp $m$, and let $V_m$ be the vertical divisor
of \cite{DM} for which the divisor
\[
D_m=K-(2g-2)H_m+V_m
\]
has degree zero on every irreducible component of every fibre, where $K$ is a canonical divisor. Then
\[
\Omega_{\mathrm{ht}}(N)=\frac12\big(h_0+h_\infty\big),\qquad h_m=-2\,\hat h(D_m),
\]
where $\hat h$ is the Néron--Tate height of the class of $D_m$ restricted to the generic fibre, which
has degree zero. In particular $\Omega_{\mathrm{ht}}(N)\le0$. If there are no elliptic fixed points,
the canonical divisor is supported on the cusps up to torsion \cite[Lemme~4.1.1]{AU97}, so that the
class of $D_m$ is torsion by the theorem of Manin and Drinfeld, and $\Omega_{\mathrm{ht}}(N)=0$. In
general, the elliptic fixed points contribute through CM points, whose heights are bounded in
\cite[\S6]{MU98}, and this gives the bound in Proposition~\ref{prop:DM}(3), see \cite[(18)]{DM}.
For the precise normalization we refer to \cite{DM}. For squarefree $N$ without
elliptic fixed points, $\Omega_{\mathrm{geo}}(N)$ coincides with the expression
$12(g^2-1)\sum_{p\mid N}\frac{\log p}{p-1}\prod_{q\mid N/p}\frac1{q+1}$ of \cite[Prop.~4.2.1]{AU97}.

\begin{lemma}\label{lem:geo}
For $N$ as in Proposition~\ref{prop:DM} and every $\epsilon>0$,
\[
\Omega_{\mathrm{geo}}(N)=g\log N+g\sum_{p^n\parallel N}\frac{2(p-3)+8p^{1-n}}{p^2-1}\,\log p
+O_\epsilon\big(N^{1/2+\epsilon}\big).
\]
\end{lemma}

\begin{proof}
Fix $p^n\parallel N$ and write $M=N/p^n$, $\xi(m)=\frac12(1-(\frac mp))$, $d=d(N)$,
$\varepsilon_j=\varepsilon_j(N)$ and $\varepsilon_j'=\varepsilon_j(M)$. By \cite[Sect.~4.4]{DM},
\begin{align*}
f(p,n,M)={}&2d^2-8d\,d(M)(p^{n-1}-1)-6(n(p-1)-4)\,d\,\varepsilon_\infty-96\,d\,\varepsilon_\infty'\\
&-\big(3(\varepsilon_2+2\varepsilon_3-4)n-2\varepsilon_3+2(1+(-1)^n)(\xi(-3)\varepsilon_3'-9\delta_{M,1})\big)\,d\,(p-1)\\
&+4(12-3\varepsilon_2-4\varepsilon_3)\,d+144\,d(p^n)\,\varepsilon_\infty'^2
+12(n(p-1)+2)(3\varepsilon_2+4\varepsilon_3-12)\,\varepsilon_\infty\\
&+2(n(p-1)+2)\big(9\varepsilon_2(\varepsilon_2'-4)+16\varepsilon_3(\varepsilon_3'-3)+12\varepsilon_2\varepsilon_3\big).
\end{align*}
We divide by $12d(p-1)$. The first two terms give
\[
\frac{2d-8d(M)(p^{n-1}-1)}{12(p-1)}=\frac{d}{12}\cdot\frac{2(p-3)}{p^2-1}+\frac{2\,d(M)}{3(p-1)},
\]
since $d(M)p^{n-1}=d/(p+1)$. The third term gives $O(n\,\varepsilon_\infty)$, the fourth
$O(\varepsilon_\infty')$, the fifth $O(n\cdot2^{\omega(N)})$, the sixth $O(1)$, the seventh
$12\varepsilon_\infty'^2/(d(M)(p-1))=O(\tau(M)^2)$ since $\varepsilon_\infty'\le\tau(M)\sqrt M$ and
$d(M)\ge M$, and the last two $O(n\,4^{\omega(N)})$. By \eqref{eq:genus-family},
$d/12=g+O_\epsilon(N^{1/2+\epsilon})$ and
\[
\frac{2\,d(M)}{3(p-1)}=\frac{d}{12}\cdot\frac{8}{p^{n-1}(p^2-1)}=g\,\frac{8p^{1-n}}{p^2-1}
+O_\epsilon\big(N^{1/2+\epsilon}\big).
\]
Hence the contribution of $p^n$ to $\Omega_{\mathrm{geo}}(N)$ is
\[
\Big(n\,g+g\,\frac{2(p-3)+8p^{1-n}}{p^2-1}\Big)\log p+O_\epsilon\big(n\,N^{1/2+\epsilon}\log p\big).
\]
Summing over $p^n\parallel N$, and using $\sum_{p^n\parallel N}n\log p=\log N$, gives the claim.
\end{proof}

For $n=1$ the coefficient in Lemma~\ref{lem:geo} is $2/(p-1)$, so that for squarefree $N$,
\[
\Omega_{\mathrm{geo}}(N)=g\log N+2g\sum_{p\mid N}\frac{\log p}{p-1}+O_\epsilon\big(N^{1/2+\epsilon}\big),
\]
in accordance with \cite[Prop.~4.2.1]{AU97}.

Combining Proposition~\ref{prop:DM} and Lemma~\ref{lem:geo}, we obtain the following reduction.

\begin{corollary}\label{cor:omega-reduction}
Let $N>1$ with $(N,6)=1$ and $N\notin\{5,7,13,25\}$. For every $\epsilon>0$,
\[
\overline\omega^2_{\mathcal X_0(N)}=2g(1-g)\,\mathcal G_\can(0,\infty)+g\log N
+g\sum_{p^n\parallel N}\frac{2(p-3)+8p^{1-n}}{p^2-1}\,\log p+O_\epsilon\big(N^{1/2+\epsilon}\big).
\]
\end{corollary}

\begin{proof}
By Proposition~\ref{prop:DM}, $\overline\omega^2_{\mathcal X_0(N)}$ is the sum of the analytic part
$2g(1-g)\mathcal G_\can(0,\infty)$, the geometric part, and the height term. The geometric part is given
by Lemma~\ref{lem:geo}, and the height term is $O(\tau(N)^2\log N)=O_\epsilon(N^\epsilon)$.
\end{proof}

Thus it remains to study the canonical Green's function $\mathcal G_\can(0,\infty)$ at the two cusps,
which we do in Section~\ref{sec:green} below.

Now let $N$ be squarefree with $(N,6)=1$. Then $\mathcal X_0(N)$ is semistable, and by
\eqref{eq:noether-general}, see also \cite[(51)]{JK2009},
\begin{equation}\label{eq:noether-X0}
12\,h_\Fal(J_0(N))=\overline\omega^2_{\mathcal X_0(N)}+\sum_{p\mid N}\delta_p\log p
+\delta_\Fal(X_0(N))-4g\log2\pi .
\end{equation}
The special fibre of $\mathcal X_0(N)$ at $p\mid N$ is described in \cite[\S4.2]{AU97}. Write
$N=pq_1\cdots q_\nu$ and $Q=\prod_{i=1}^\nu(q_i+1)=d(N)/(p+1)$. The fibre consists of two copies of
$X_0(N/p)\otimes\mathbb F_p$, which meet transversally in
\begin{equation}\label{eq:Sp}
S'_p=Q\,\frac{p-1}{12}-2^\nu\Big(\frac u2+\frac v3\Big)
\end{equation}
points, together with $2^\nu u$ components meeting both copies once and $2^\nu v$ pairs of
components contributing three nodes each, where $u,v\in\{0,1\}$ are as in \cite[\S4.2]{AU97}.

Thus, by \eqref{eq:noether-X0}, the Faltings height of $J_0(N)$ is determined by three quantities.
The numbers $\delta_p$ are computed from this description of the special fibres, the self-intersection
$\overline\omega^2_{\mathcal X_0(N)}$ is reduced by Corollary~\ref{cor:omega-reduction} to the canonical
Green's function, which we bound in Section~\ref{sec:green}, and Faltings's delta function is given by
Theorem~\ref{thm:delta-modular}, from \cite{JKSS}.

\subsection{Scattering constants, Kronecker limit functions and the Selberg constant}\label{sec:bg-scattering}
Let $\varphi(s)=\sqrt\pi\,\Gamma(s-\frac12)\zeta_{\mathbb Q}(2s-1)/(\Gamma(s)\zeta_{\mathbb Q}(2s))$
be the scattering function of $\mathrm{PSL}_2(\mathbb Z)$. It has residue $3/\pi$ at $s=1$, and its
constant term at $s=1$ is
\begin{equation}\label{eq:scattering-C}
\mathcal C=\frac6\pi\Big(1-\log4\pi-12\,\zeta_{\mathbb Q}'(-1)\Big),
\qquad\text{that is,}\qquad
\varphi(s)=\frac{3/\pi}{s-1}+\mathcal C+O(s-1).
\end{equation} For every $N$, the scattering
function of $\Gamma_0(N)$ between the cusps $\infty$ and $0$ is
\[
\varphi_{\infty0}(s)=\varphi(s)\,N^{-s}\prod_{p\mid N}\frac{p^{2s}-p}{p^{2s}-1},
\]
see \cite{Hej83,Hux84}, as well as \cite[p.~247]{DI82} and \cite[(6.1)]{MvP}. Expanding at $s=1$ gives \cite[(6.4)]{MvP}
\begin{equation}\label{eq:C0inf}
\mathcal C_{0\infty}=\frac1{\vol(Y_0(N))}\Big(\frac\pi3\,\mathcal C-\log N
+\sum_{p\mid N}\frac{2p\log p}{p^2-1}\Big).
\end{equation}

\begin{lemma}\label{lem:scattering-other}
There is an absolute constant $C$ such that for every cusp $a$ of $\Gamma_0(N)$,
\[
|\mathcal C_{a\infty}|+|\mathcal C_{a0}|\le C\,\frac{\log N}{\vol(Y_0(N))}.
\]
\end{lemma}

\begin{proof}
Let $a=m/n$ with $n\mid N$. By the explicit scattering functions of \cite{Hej83,Hux84}, see also \cite[p.~247]{DI82}, as evaluated
in the proofs of \cite[Lemmas~6.2 and 6.3]{MvP},
\begin{align*}
\vol(Y_0(N))\,\mathcal C_{a\infty}&=\frac\pi3\mathcal C+\log\frac{(n,N/n)}{nN}
-\sum_{p\mid N}\frac{2\log p}{p^2-1}+\sum_{p\mid N/n}\frac{2\log p}{p-1},\\
\vol(Y_0(N))\,\mathcal C_{a0}&=\frac\pi3\mathcal C+\log\frac{(n^2,N)}{N^2}
-\sum_{p\mid N}\frac{2\log p}{p^2-1}+\sum_{p\mid n}\frac{2\log p}{p-1}.
\end{align*}
Each term on the right-hand side is $O(\log N)$, since $\sum_{p\mid N}\log p/(p-1)\le\log N$.
\end{proof}

Let $\mathcal K_\infty$ and $\mathcal K_0$ be the Kronecker limit functions of $\Gamma_0(N)$ at the
cusps $\infty$ and $0$, and let $\mathcal K^{(1)}$ be the Kronecker limit function of
$\mathrm{PSL}_2(\mathbb Z)$. By Kronecker's first limit formula, $\mathcal K^{(1)}$ is given explicitly in
terms of $\log(\mathrm{Im}(z)^{1/2}|\eta(z)|^2)$, where $\eta$ is the Dedekind eta function, and the
Kronecker limit functions of congruence subgroups at their cusps were evaluated explicitly in
\cite{Gol73}. By \cite[Lemma~7.1]{MvP}, which rests on the expression of the Eisenstein
series of $\Gamma_0(N)$ through that of $\mathrm{PSL}_2(\mathbb Z)$ in \cite[p.~240]{GZ86},
\begin{equation}\label{eq:K-level-one}
\mathcal K_0(z)+\mathcal K_\infty(z)+\frac2{\vol(Y_0(N))}\Big(\log N-\sum_{p\mid N}\frac{\log p}{p+1}\Big)
=\frac1N\prod_{p\mid N}\frac{p^2}{p^2-1}\sum_{d\mid N}\frac{\mu(d)}d
\Big(\mathcal K^{(1)}\Big(\frac{Nz}d\Big)+\mathcal K^{(1)}(dz)\Big).
\end{equation}

\begin{lemma}\label{lem:kronecker-elliptic}
Let $(N,6)=1$ and let $e$ be an elliptic fixed point of $\Gamma_0(N)$, of order $2$ or $3$. Put
$e^*=i$ if $e$ has order $2$ and $e^*=\varrho=\frac12(1+i\sqrt3)$ if $e$ has order $3$. Then
\[
\mathcal K_0(e)+\mathcal K_\infty(e)=\frac{2\pi}{3\vol(Y_0(N))}\,\mathcal K^{(1)}(e^*)
-\frac2{\vol(Y_0(N))}\Big(\log N-\sum_{p\mid N}\frac{\log p}{p+1}\Big).
\]
In particular $\mathcal K_0(e)+\mathcal K_\infty(e)=O(\log N/\vol(Y_0(N)))$.
\end{lemma}

\begin{proof}
Since $\mathcal K_0$ and $\mathcal K_\infty$ are $\Gamma_0(N)$-invariant, we may replace $e$ by a
$\Gamma_0(N)$-equivalent point. For an integer $n$, consider the elements
\[
\gamma_2=\begin{pmatrix}n&-1\\ n^2+1&-n\end{pmatrix}\qquad\text{and}\qquad
\gamma_3=\begin{pmatrix}n&-1\\ n^2-n+1&1-n\end{pmatrix},
\]
which lie in $\Gamma_0(N)$ if $n^2+1\equiv0\bmod N$, respectively $n^2-n+1\equiv0\bmod N$, and are
elliptic of order $2$, respectively $3$. Every elliptic fixed point of order $2$ is
$\Gamma_0(N)$-equivalent to the fixed point $e=(n+i)/(n^2+1)$ of $\gamma_2$ for some $n$ with
$n^2+1\equiv0\bmod N$, see \cite[Ch.~1]{Shi71} and \cite[(2.23)]{MvP}. This point is a root of the form
$(n^2+1)z^2-2nz+1$. For $d\mid N$, the points $de$ and $Ne/d$ are therefore roots of the integral
forms
\[
\frac{n^2+1}d\,w^2-2nw+d\qquad\text{and}\qquad\frac{(n^2+1)d}N\,w^2-2nw+\frac Nd,
\]
which have discriminant $-4$, because $d\mid N\mid n^2+1$. Since the class number of discriminant $-4$
is one, $de$ and $Ne/d$ are $\mathrm{PSL}_2(\mathbb Z)$-equivalent to $i$. Similarly, every elliptic
fixed point of order $3$ is equivalent to the fixed point $e$ of $\gamma_3$ for some $n$ with
$n^2-n+1\equiv0\bmod N$, which is a root of $(n^2-n+1)z^2-(2n-1)z+1$, and the same argument with discriminant $-3$ shows that $de$ and $Ne/d$ are equivalent to $\varrho$. Since
$\mathcal K^{(1)}$ is $\mathrm{PSL}_2(\mathbb Z)$-invariant, all values of $\mathcal K^{(1)}$ on the
right-hand side of \eqref{eq:K-level-one} at $z=e$ equal $\mathcal K^{(1)}(e^*)$. Finally,
\[
\frac1N\prod_{p\mid N}\frac{p^2}{p^2-1}\sum_{d\mid N}\frac{\mu(d)}d
=\frac1N\prod_{p\mid N}\frac{p}{p+1}=\frac{\pi}{3\vol(Y_0(N))}
\]
by \eqref{eq:genus-family}, which gives the claim.
\end{proof}

Lemma~\ref{lem:kronecker-elliptic} sharpens \cite[Lemmas~7.2 and 7.3]{MvP}, where the values of
$\mathcal K^{(1)}$ at the points $de$ and $Ne/d$ are bounded without reducing them to $i$ or
$\varrho$. Finally, the Selberg constant of $Y_0(N)$ satisfies
\begin{equation}\label{eq:cY}
-O(\log N)\le c_{Y_0(N)}\le O_\epsilon(N^\epsilon)
\end{equation}
by \cite[Thm.~3.3, \S\S5.2--5.3]{JK01}.

\section{Bounds on canonical Green's functions}\label{sec:green}

In this section we prove the bounds on canonical Green's functions that we need in
Section~\ref{sec:omega}. For compact hyperbolic Riemann surfaces, the canonical Green's function
was expressed in terms of hyperbolic heat kernels, and bounded in terms of hyperbolic invariants,
in \cite{JK06}. These results were extended to non-compact hyperbolic Riemann orbisurfaces of
finite volume in \cite{Ary14}. The first main result of this section is an identity for the
canonical Green's function at two cusps, Proposition~\ref{prop:A-green}. It is contained in the
proof of \cite[Thm.~2.13]{AryAbh}, see \cite[(80)]{AryAbh}, and in \cite[(2.56)]{Maj}. The published
statements \cite[Thm.~2.13]{AryAbh} and \cite[Thm.~1.1]{MvP} only bound the terms that we need
exactly, so we give the proof, following \cite[\S2]{AryAbh}, \cite[\S\S2.3--2.4]{Maj} and, for the
contributions of the elliptic fixed points, \cite[\S\S3--5]{MvP}. The second main result, Proposition~\ref{prop:Chyp}, is a new bound
for the energy constant.

We state Proposition~\ref{prop:A-green} for an arbitrary cofinite Fuchsian group, but in this paper we
apply it only to $\Gamma=\Gamma_0(N)$ and the cusps $\{P_k,P_l\}=\{0,\infty\}$, in the proof of
Theorem~\ref{thm:omega}. We do need elliptic elements and an arbitrary number of cusps, since
$\Gamma_0(N)$ has elliptic fixed points for many $N$ prime to $6$, and up to about $\sqrt N$ cusps when
$N$ is not squarefree. The proof uses only the structure of a cofinite group, so the generality costs
nothing, and the statement may be useful for other congruence subgroups.

Throughout this section, $\Gamma$ is a cofinite Fuchsian group with inequivalent cusps
$P_1,\dots,P_{p_\Gamma}$, scaling matrices $\sigma_{P_j}$, and inequivalent elliptic fixed points
$e_1,\dots,e_{e_\Gamma}$ of orders $m_1,\dots,m_{e_\Gamma}$. We put
$S_\Gamma=\sum_j(1-1/m_j)$. As in
Section~\ref{sec:bg-hyperbolic}, $Y=\Gamma\backslash\mathbb H$ carries the hyperbolic metric, with volume
$\vol(Y)$, and $X$ is its compactification, of genus $g\ge1$. We use the notation of
\cite{Maj,Ary14} recalled in the following display, together with
$y_k(z)=\mathrm{Im}(\sigma_{P_k}^{-1}z)$ for $z$ near $P_k$, where a scaling matrix $\sigma_{P_k}\in\mathrm{PSL}_2(\mathbb R)$ is  such that $
\sigma_{P_k}\infty=P_k$, $\sigma_{P_k}^{-1}\Gamma_{P_k}\sigma_{P_k}=\langle T
 \rangle, $
where $T=\left( \begin{smallmatrix} 1 & 1\\ 0 & 1 \end{smallmatrix} \right)$ and $\Gamma_{P_k}$ is the stabilizer of $P_k$.
The parabolic Eisenstein series at $P_j$,  $E_{P_j}(z,s)= \sum_{\gamma\in\Gamma_{P_j}\backslash\Gamma}
 {\rm Im}(\sigma_{P_j}^{-1}\gamma z)^s$ defines the Kronecker limit function $\mathcal K_{P_j}$ as the constant term in its Laurent series expansion
$$
  \mathcal K_{P_j}(z)=\lim_{s\to1}\Big(E_{P_j}(z,s)-\frac1{\vol(Y)(s-1)}\Big),
$$
see \cite[formula (2.5)]{MvP} and \cite[formula (5)]{AryAbh}.  If
$\varphi_{P_kP_l}(s)$ denotes the corresponding scattering coefficient (arising in the Fourier expansion of the series $E_{P_j}$ at the cusp $P_k$), then
\begin{equation}\label{eq:Cdef}
 \varphi_{P_kP_l}(s)=\frac1{\vol(Y)(s-1)}+C_{P_kP_l}+O(s-1),
\end{equation}
which is \cite[formula (2.10)]{MvP}.

For $z,w\in\mathbb H$, the free-space Green's function $g_{\mathbb H}$ is given by $g_{\mathbb H}(z,w)= \log\left(1+u(z,w)^{-1}\right)$, where $u(z,w)=\frac{|z-w|^2}{4{\rm Im} z{\rm Im} w}$. The contributions of the  parabolic and elliptic  elements to the hyperbolic Green's function are
$$
P_\Gamma(z)=\sum_{\substack{\gamma\in\Gamma\\ \gamma\text{ parabolic}}}g_{\mathbb H}(z,\gamma z),\qquad
E_\Gamma(z)=\sum_{\substack{\gamma\in\Gamma\setminus\{\pm1\}\\ \gamma\text{ elliptic}}}g_{\mathbb H}(z,\gamma z)
$$
The automorphic heat kernel  $K_Y$ of $Y$ is defined for $z,w\in\mathbb H$ as
$$
K_Y(t; z,w)= \sum_{\gamma\in\Gamma}K_{\mathbb H}(t;d(z,\gamma w))
$$
where
\begin{equation*}\label{eq:KH-formula}
K_{\mathbb H}(t;r)=\frac{\sqrt2\,e^{-t/4}}{(4\pi t)^{3/2}}\int_r^\infty
\frac{u\,e^{-u^2/4t}}{\sqrt{\cosh u-\cosh r}}\,du .
\end{equation*}
is the heat kernel on the free space. The contribution form the hyperbolic elements to $K_Y$ is given by
$$
\HK_\hyp(t;z)=\sum_{\substack{\gamma\in\Gamma\\ \gamma\text{ hyperbolic}}}K_{\mathbb H}\big(t;d(z,\gamma z)\big).
$$

Following the notation of \cite{AryAbh, Ary14, MvP} we further introduce functions
\begin{align} \nonumber
H_\Gamma(z)&=4\pi\int_0^\infty\Big(\HK_\hyp(t;z)-\frac1{\vol(Y)}\Big)dt,\qquad
\Phi_Y(\zeta)=\int_0^\infty\Delta_{\hyp,\zeta}K_Y(t;\zeta,\zeta)\,dt,\\
C_\hyp&=\int_{Y\times Y}\mathcal G_\hyp(\xi,\zeta)\,\Phi_Y(\xi)\,\Phi_Y(\zeta)\,\mu_\hyp(\xi)\,\mu_\hyp(\zeta), \label{eq:A-notation}
\end{align}
where $\mathcal G_\hyp$ is the  hyperbolic Green's function, normalized by
$\int_Y\mathcal G_\hyp(z,w)\,\mu_\hyp(w)=0$. These are the objects denoted by $H_\Gamma$, $F$, and $C_{\hyp}$ in
\cite[formulas (2.17)--(2.18)]{MvP}; the relation between $\Phi_Y$ and the heat kernel is also the one used in \cite[Corollary 3.12]{Ary14}.

Finally, we let $c_Y$ denote the Selberg constant of $Y$. The latter is the
constant term at $s=1$ of the logarithmic derivative of the Selberg zeta function $Z_Y$ of $Y$, namely
\begin{equation}\label{eq:selberg-constant}
\frac{Z_Y'}{Z_Y}(s)=\frac1{s-1}+c_Y+O(s-1)\qquad(s\to1).
\end{equation}
The function
$\Phi_Y$ is the analogue for $Y$ of the function $\Delta F$ of \cite[\S2.3]{JKSS}, and
$C_\hyp$ is the energy constant. Note that $\Phi_Y$ involves the full heat kernel, including the
contributions of the parabolic and the elliptic elements, whereas $H_\Gamma$ involves only the
hyperbolic elements. The contribution of the identity element is constant on $Y$, and is therefore
annihilated by $\Delta_\hyp$. If
$\Gamma$ is cocompact, then $\Phi_Y=\Delta F$ with $F$ as in \cite[\S2.3]{JKSS}. Since
$\mathcal G_\hyp$ acts as $4\pi\Delta_\hyp^{-1}$ on functions orthogonal to the constants, it follows
that $C_\hyp=4\pi\langle\Delta F,F\rangle=4\pi I(X)$ in that case. Thus $C_\hyp$ is the analogue for $Y$ of
the energy term $I(X)$. By the Gauss--Bonnet formula,
\begin{equation}\label{eq:A-GB}
\vol(Y)=2\pi\big(2g-2+p_\Gamma+S_\Gamma\big).
\end{equation}

\begin{lemma}\label{lem:A-green-hyp}
For $z,w\in Y$ different from the elliptic fixed points we have
\begin{equation}\label{eq:A-diff}
\mathcal G_\hyp(z,w)-\mathcal G_\can(z,w)=\phi(z)+\phi(w),
\end{equation}
where
\begin{equation}\label{eq:A-phi}
\begin{aligned}
\phi(z)={}&\frac1{8\pi g}\int_Y\mathcal G_\hyp(z,\zeta)\,\Delta_{\hyp,\zeta}P_\Gamma(\zeta)\,
\mu_\hyp(\zeta)+\frac{H_\Gamma(z)}{2g}+\frac{E_\Gamma(z)}{2g}-\frac1{2g}\int_YE_\Gamma\,\mu_\shyp\\
&-\frac1{2g}\sum_{j=1}^{e_\Gamma}\Big(1-\frac1{m_j}\Big)\mathcal G_\hyp(z,e_j)
-\frac{C_\hyp}{8g^2}-\frac{2\pi(c_Y-1)}{g\,\vol(Y)}.
\end{aligned}
\end{equation}
Moreover, for fixed $w$ and $z\to P_k$,
\begin{equation}\label{eq:A-ghyp-cusp}
\mathcal G_\hyp(z,w)=4\pi\mathcal K_{P_k}(w)-\frac{4\pi}{\vol(Y)}-\frac{4\pi}{\vol(Y)}\log y_k(z)+o(1).
\end{equation}
\end{lemma}

\begin{proof}
The identities \eqref{eq:A-diff} and \eqref{eq:A-phi} are \cite[Prop.~3.8]{MvP}. Without elliptic
fixed points they are \cite[(29), (30)]{AryAbh}, see also \cite[(94)]{Ary14} and \cite[Prop.~2.3.3]{Maj}. It follows
from the expression of $\mathcal G_\can-\mathcal G_\hyp$ through the canonical measure,
\cite[Prop.~2.2.3]{Maj}, which extends the corresponding formula of \cite{JK06} for compact surfaces
to cofinite groups, by decomposing the heat kernel into its parabolic and hyperbolic parts.

The asymptotic \eqref{eq:A-ghyp-cusp} is \cite[(19)]{AryAbh}.
\end{proof}

In our next lemma, we need some further notation. Namely, let
\[
 \mathcal P_{{\rm gen},P_j}(z)=\sum_{n\in\mathbb Z\setminus\{0\}}
 g_{\mathbb H}(\sigma_{P_j}^{-1}z,T^n\sigma_{P_j}^{-1}z).
\]
The decomposition
\begin{equation}\label{eq:Pdecomp}
 \mathcal P_\Gamma(z)=\sum_{j=1}^{p_\Gamma}
 \sum_{\eta\in\Gamma_{P_j}\backslash\Gamma}\mathcal P_{{\rm gen},P_j}(\eta z)
\end{equation}
is proved in \cite[Lemma 3.2, formula (39)]{Ary14}; absolute and locally uniform convergence is part of that lemma.  Moreover,
\begin{equation}\label{eq:f}
 \Delta_{\hyp}\mathcal P_{{\rm gen},P_j}(\sigma_{P_j}(u+iv))
 =f(v):=2\left(\frac{2\pi v}{\sinh(2\pi v)}\right)^2-2,
\end{equation}
as in \cite[Remark 3.4, formula (50)]{Ary14}; compare also \cite[formula (23)]{AryAbh}.

\begin{lemma}\label{lem:A-cusp-asymptotics}
Let $z\to P_k$ and put $y=y_k(z)$.
\begin{enumerate}
\item The function $H_\Gamma$ satisfies
\begin{equation}\label{eq:A-H}
H_\Gamma(z)=4\pi\,\mathcal C_{P_kP_k}-\frac{8\pi}{\vol(Y)}\log y-\frac{4\pi}{\vol(Y)}+o(1).
\end{equation}
\item The Kronecker limit functions satisfy
\begin{equation}\label{eq:A-K}
\mathcal K_{P_j}(z)=\delta_{jk}\,y+\mathcal C_{P_jP_k}-\frac{\log y}{\vol(Y)}+O\big(e^{-2\pi y}\big).
\end{equation}
\item With $w=u+iv$  and $f$ as in \eqref{eq:f} we have
\begin{equation}\label{eq:unfold}
\frac1{8\pi g}\int_Y\mathcal G_\hyp(z,\zeta)\,\Delta_{\hyp,\zeta}P_\Gamma(\zeta)\,\mu_\hyp(\zeta)
=\frac1{8\pi g}\sum_{j=1}^{p_\Gamma}\int_0^\infty\!\!\int_0^1\mathcal G_\hyp(z,\sigma_{P_j}w)\,
f(v)\,\frac{du\,dv}{v^2}.
\end{equation}
For $v>1/y$,
\begin{equation}\label{eq:A-uint}
\int_0^1\mathcal G_\hyp(z,\sigma_{P_j}w)\,du=4\pi\mathcal K_{P_j}(z)-\frac{4\pi}{\vol(Y)}
-\frac{4\pi\log v}{\vol(Y)}+4\pi\,\delta_{jk}\,\min\{v-y,0\}.
\end{equation}
The part of the $v$-integral over $0<v<1/y$ tends to zero, and
\begin{equation}\label{eq:A-log}
\Big|\frac1{8\pi g}\sum_{j=1}^{p_\Gamma}\int_{1/y}^\infty\frac{4\pi\log v}{\vol(Y)}\,f(v)\,\frac{dv}{v^2}\Big|
\le\Big(\frac{4\pi^2}3+1\Big)\frac{p_\Gamma}{g\,\vol(Y)}.
\end{equation}
\item The function $E_\Gamma$ satisfies $E_\Gamma(z)\to0$ as $z\to P_k$, and
\begin{equation}\label{eq:A-E}
\Big|\int_YE_\Gamma\,\mu_\shyp\Big|\le\frac{4\pi\log2}{\vol(Y)}\sum_{j=1}^{e_\Gamma}(m_j-1).
\end{equation}
\end{enumerate}
\end{lemma}

\begin{proof}
For (1), Proposition 3.10 of \cite{Ary14} proves the more general orbifold expansion
\[
 \mathcal E_\Gamma(z)+\mathcal H_\Gamma(z)
 =4\pi C_{P_kP_k}-\frac{8\pi}{\vol(Y)}\log y
 -\frac{4\pi}{\vol(Y)}+O(y^{-1});
\]
see in particular \cite[Proposition 3.10, equations (63)--(65)]{Ary14}.
Since $\mathcal E_\Gamma(z)\to0$ at a cusp by \cite[Lemma 3.6]{Ary14}, this gives \eqref{eq:A-H}.  In the torsion-free case it is exactly \cite[Lemma 1.3, formula (26)]{AryAbh}.

For (2), take the constant term at $s=1$ in the Fourier expansion
\cite[formula (2.7)]{MvP}, use the Laurent expansion of the scattering coefficient
\cite[formula (2.10)]{MvP}, and use $K_{1/2}(t)=(\pi/(2t))^{1/2}e^{-t}$.  The resulting calculation is recorded in \cite[Lemma 3.2, formulas (3.1)--(3.3)]{MvP}.  This proves both the indexing $C_{P_jP_k}$ and the remainder in \eqref{eq:A-K}.

For (3), apply \eqref{eq:Pdecomp} and \eqref{eq:f}.  The formal unfolding is
\cite[Proposition 2.3, equations (44)--(49)]{AryAbh}.  Absolute convergence of the part $0<v<1/y$, together with its $o(1)$ asymptotic, is \cite[Lemma 2.4, formula (50)]{AryAbh}.  The zeroth Fourier coefficient \eqref{eq:A-uint} is exactly the combination of \cite[Lemma 2.2, formulas (39) and (40)]{AryAbh}; in the interval $1/y<v<y$ formula (39) supplies $4\pi\delta_{jk}(v-y)$, while formula (40) applies for $v>y$.

The remaining terms are treated separately in \cite[Lemmas 2.5--2.8]{AryAbh}: Lemma 2.5 evaluates the part containing $\mathcal K_{P_j}(z)-1/\vol(Y)$; Lemma 2.6 handles the logarithmic integral; Lemmas 2.7 and 2.8 evaluate the correction from the same cusp.  Their combination is \cite[Proposition 2.9, formulas (70)--(71)]{AryAbh}.  In the notation used here, the uniform estimate for the residual logarithmic integral is stated directly in \cite[Proposition 3.3, formula (3.4)]{MvP}, whose proof invokes \cite[Lemma 7.1.9]{Maj}; this yields \eqref{eq:A-log}.

For (4), the vanishing at cusps is part of \cite[Lemma 3.6]{Ary14}.  The sharper integral estimate \eqref{eq:A-E} is proved by unfolding the elliptic conjugacy classes in \cite[Lemma 3.6, formulas (3.5)--(3.9)]{MvP}; the final polar-coordinate integral equals $4\pi\log2$.
\end{proof}

\begin{proposition}[{\cite[(80)]{AryAbh}, \cite[(2.56)]{Maj}}]\label{prop:A-green}
For inequivalent cusps $P_k,P_l$ of $\Gamma$,
\begin{align*}
\mathcal G_\can(P_k,P_l)={}&4\pi\,\mathcal C_{P_kP_l}
+\frac{2\pi}g\sum_{j\ne k}\mathcal C_{P_kP_j}+\frac{2\pi}g\sum_{j\ne l}\mathcal C_{P_lP_j}
+\frac{4\pi c_Y}{g\,\vol(Y)}\\
&+\frac{2\pi}g\sum_{j=1}^{e_\Gamma}\Big(1-\frac1{m_j}\Big)\big(\mathcal K_{P_k}(e_j)+\mathcal K_{P_l}(e_j)\big)
+\frac1g\int_YE_\Gamma\,\mu_\shyp-\frac{4\pi S_\Gamma}{g\,\vol(Y)}\\
&+\frac{C_\hyp}{4g^2}-\frac{4\pi}{\vol(Y)}+\frac{2\log(4\pi)}g
-\frac{4\pi p_\Gamma}{g\,\vol(Y)}+\mathcal R,
\end{align*}
where $c_Y$ is the Selberg constant of $Y$, see \eqref{eq:selberg-constant}, $C_\hyp$ is the energy
constant, see \eqref{eq:A-notation}, and
\[
|\mathcal R|\le2\Big(\frac{4\pi^2}3+1\Big)\frac{p_\Gamma}{g\,\vol(Y)}.
\]
\end{proposition}

\begin{proof}
We first evaluate two explicit integrals, see also \cite[Lemmas~2.6, 2.8 and 2.9]{AryAbh}. The function $f$ satisfies $f(v)=-\frac{8\pi^2}3v^2+O(v^4)$ as $v\to0$ and $f(v)\to-2$ exponentially
as $v\to\infty$. Since
\[
\frac{d}{dv}\Big(-4\pi\coth(2\pi v)+\frac2v\Big)=\frac{8\pi^2}{\sinh^2(2\pi v)}-\frac2{v^2}=\frac{f(v)}{v^2},
\]
and $-4\pi\coth(2\pi v)+\frac2v\to0$ as $v\to0$, we have
\begin{equation}\label{eq:A-int1}
\int_{1/y}^\infty f(v)\,\frac{dv}{v^2}=-4\pi+\frac{8\pi^2}{3y}+O(y^{-3}),\qquad
\int_{1/y}^yf(v)\,\frac{dv}{v^2}=-4\pi\coth(2\pi y)+\frac2y+\frac{8\pi^2}{3y}+O(y^{-3}).
\end{equation}
Next, with $x=2\pi v$ and the antiderivative $\frac{d}{dx}(-x\coth x+\log\sinh x)=\frac{x}{\sinh^2x}$,
\[
\int_{1/y}^y\frac{8\pi^2v}{\sinh^2(2\pi v)}\,dv=2\Big[-x\coth x+\log\sinh x\Big]_{2\pi/y}^{2\pi y}
=2\big(1-\log(4\pi)+\log y\big)+o(1),
\]
and therefore
\begin{equation}\label{eq:A-int2}
\int_{1/y}^yf(v)\,\frac{dv}v=\int_{1/y}^y\frac{8\pi^2v}{\sinh^2(2\pi v)}\,dv-4\log y
=2-2\log(4\pi)-2\log y+o(1).
\end{equation}
Combining \eqref{eq:A-int1} and \eqref{eq:A-int2},
\begin{equation}\label{eq:A-int3}
\frac1{2g}\int_{1/y}^y(v-y)\,f(v)\,\frac{dv}{v^2}
=\frac1{2g}\Big(4\pi y\coth(2\pi y)-2-\frac{8\pi^2}3\Big)+\frac{1-\log(4\pi)-\log y}g+o(1).
\end{equation}
This agrees with \cite[(59), (62)]{AryAbh} and \cite[(2.31)]{Maj}.

We now complete the proof. Let $z\to P_k$ and $y=y_k(z)$. We write
\[
\Phi_k(z)=\frac1{8\pi g}\int_Y\mathcal G_\hyp(z,\zeta)\,\Delta_{\hyp,\zeta}P_\Gamma(\zeta)\,\mu_\hyp(\zeta)
\]
for the first term of \eqref{eq:A-phi}. By
Lemma~\ref{lem:A-cusp-asymptotics}(3), and since $\vol(Y)$ in \eqref{eq:A-uint} is a constant, $\Phi_k(z)$ is, up to $o(1)$, the sum of
three contributions.

The first comes from the terms $4\pi\mathcal K_{P_j}(z)-4\pi/\vol(Y)$ in \eqref{eq:A-uint},
integrated over $v>1/y$. By \eqref{eq:A-int1} and \eqref{eq:A-K} it equals
\[
\frac1{8\pi g}\sum_{j}\Big(4\pi\mathcal K_{P_j}(z)-\frac{4\pi}{\vol(Y)}\Big)
\Big(-4\pi+\frac{8\pi^2}{3y}\Big)
=\frac{2\pi}g\Big(-y+\frac{2\pi}3-\sum_j\mathcal C_{P_jP_k}+\frac{p_\Gamma(\log y+1)}{\vol(Y)}\Big)+o(1).
\]
The second comes from the terms $-4\pi\log v/\vol(Y)$, and is bounded by \eqref{eq:A-log}. We call
it $\mathcal R_k$. The third comes from $4\pi\delta_{jk}\min\{v-y,0\}$, so only $j=k$ and $1/y<v<y$
contribute, and it equals \eqref{eq:A-int3}. Adding up, the terms $\pm2\pi y/g$ cancel up to
$\frac{2\pi}g\,y(\coth(2\pi y)-1)=o(1)$, the terms $\pm\frac{4\pi^2}{3g}$ and $\pm\frac1g$ cancel,
and we obtain
\begin{equation}\label{eq:A-Phi}
\Phi_k(z)=\Big(\frac{2\pi p_\Gamma}{g\,\vol(Y)}-\frac1g\Big)\log y-\frac{2\pi}g\sum_j\mathcal C_{P_kP_j}
-\frac{\log(4\pi)}g+\frac{2\pi p_\Gamma}{g\,\vol(Y)}+\mathcal R_k+o(1).
\end{equation}
By \eqref{eq:A-GB},
\[
\frac{2\pi p_\Gamma}{g\vol(Y)}-\frac1g=\frac{4\pi}{g\vol(Y)}-\frac{4\pi}{\vol(Y)}-\frac{2\pi S_\Gamma}{g\vol(Y)}.
\]
We insert \eqref{eq:A-Phi} and \eqref{eq:A-H} into \eqref{eq:A-phi}, together with $E_\Gamma(z)\to0$
from Lemma~\ref{lem:A-cusp-asymptotics}(4) and, by \eqref{eq:A-ghyp-cusp} with $w=e_j$,
\[
\mathcal G_\hyp(z,e_j)=4\pi\mathcal K_{P_k}(e_j)-\frac{4\pi}{\vol(Y)}-\frac{4\pi}{\vol(Y)}\log y+o(1).
\]
The coefficient of $\log y$ becomes
\[
\frac{4\pi}{g\vol(Y)}-\frac{4\pi}{\vol(Y)}-\frac{2\pi S_\Gamma}{g\vol(Y)}-\frac{4\pi}{g\vol(Y)}
+\frac{2\pi S_\Gamma}{g\vol(Y)}=-\frac{4\pi}{\vol(Y)},
\]
and the terms $\pm\frac{2\pi}{g\vol(Y)}$ cancel, so
\begin{equation}\label{eq:A-phi-cusp}
\begin{aligned}
\phi(z)={}&-\frac{4\pi}{\vol(Y)}\log y_k(z)-\frac{2\pi}g\sum_{j\ne k}\mathcal C_{P_kP_j}
-\frac{2\pi}g\sum_{j=1}^{e_\Gamma}\Big(1-\frac1{m_j}\Big)\mathcal K_{P_k}(e_j)
-\frac1{2g}\int_YE_\Gamma\,\mu_\shyp\\
&-\frac{\log(4\pi)}g+\frac{2\pi(p_\Gamma+S_\Gamma-c_Y)}{g\,\vol(Y)}-\frac{C_\hyp}{8g^2}+\mathcal R_k+o(1).
\end{aligned}
\end{equation}
Now fix $w$ and let $z\to P_k$. By \eqref{eq:A-ghyp-cusp} and \eqref{eq:A-phi-cusp}, the terms in
$\log y_k(z)$ cancel, and
\begin{align*}
A(w):={}&\lim_{z\to P_k}\big(\mathcal G_\hyp(z,w)-\phi(z)\big)\\
={}&4\pi\mathcal K_{P_k}(w)-\frac{4\pi}{\vol(Y)}+\frac{2\pi}g\sum_{j\ne k}\mathcal C_{P_kP_j}
+\frac{2\pi}g\sum_{j=1}^{e_\Gamma}\Big(1-\frac1{m_j}\Big)\mathcal K_{P_k}(e_j)
+\frac1{2g}\int_YE_\Gamma\,\mu_\shyp\\
&+\frac{\log(4\pi)}g-\frac{2\pi(p_\Gamma+S_\Gamma-c_Y)}{g\,\vol(Y)}+\frac{C_\hyp}{8g^2}-\mathcal R_k .
\end{align*}
Finally let $w\to P_l$. By \eqref{eq:A-K} with $k\ne l$,
$4\pi\mathcal K_{P_k}(w)=4\pi\mathcal C_{P_kP_l}-\frac{4\pi}{\vol(Y)}\log y_l(w)+o(1)$, and by
\eqref{eq:A-phi-cusp} for the cusp $P_l$ the logarithms cancel again. Hence
\[
\mathcal G_\can(P_k,P_l)=\lim_{w\to P_l}\big(A(w)-\phi(w)\big)
\]
equals the expression in Proposition~\ref{prop:A-green}, with $\mathcal R=-\mathcal R_k-\mathcal R_l$.
\end{proof}

The terms $-\frac{4\pi}{\vol(Y)}-\frac{4\pi p_\Gamma}{g\vol(Y)}=-\frac{4\pi(p_\Gamma+g)}{g\vol(Y)}$ in
Proposition~\ref{prop:A-green} agree with \cite[(80)]{AryAbh}. In \cite[(2.56)]{Maj} the term
$-4\pi p_\Gamma/(g\vol(Y))$ appears as $+2\pi p_\Gamma/(g\vol(Y))$. Terms of this size contribute only
$O(p_\Gamma)$ in Section~\ref{sec:omega}.

In \cite{MvP} the energy constant is bounded by $C_\hyp=O(g)$, using the sup-norm of
$\mu_\can/\mu_\shyp$. By Proposition~\ref{prop:A-green}, it enters $2g(1-g)\mathcal G_\can(P_k,P_l)$
through the term $-(g-1)C_\hyp/(2g)$, so this bound gives only $O(g)$. The following result
improves the bound of \cite{MvP} for $\Gamma_0(N)$, using the methods of \cite[\S3]{JKSS}. It is
Theorem~\ref{thm:main-energy} of the introduction.

\begin{proposition}\label{prop:Chyp}
Let $\Gamma=\Gamma_0(N)$ with $N$ arbitrary. For every $\epsilon>0$,
\[
0\le C_\hyp\le C_\epsilon\,g\,N^{-1/4+\epsilon}.
\]
\end{proposition}

\begin{proof}
Let $q$ and $\rho$ be as in Section~\ref{sec:bg-hyperbolic}, and let
$n'=p_\Gamma+\sum_j(1-1/\mathrm{ord}(e_j))$, where $p_\Gamma$ is the number of cusps and the $e_j$
are the elliptic fixed points. By the Gauss--Bonnet formula, $\vol(Y)/(2\pi)=2g-2+n'$. By
\cite[(3.1)]{MvP}, see also \cite[Prop.~4.1]{JK-ALM},
\[
g\,\mu_\can=\Big(\frac1{4\pi}+\frac1{\vol(Y)}\Big)\mu_\hyp+\frac12\,\Phi_Y\,\mu_\hyp ,
\qquad\text{hence}\qquad
\Phi_Y=\frac{2g}{\vol(Y)}\,\rho-\frac{n'}{\vol(Y)}.
\]
Since $\int_Y\rho\,\mu_\shyp=0$ and $\mathcal G_\hyp$ annihilates constants, only the part
$F_0=(2g/\vol(Y))\rho$ of $\Phi_Y$ contributes to $C_\hyp$. On the orthogonal complement of the constants,
the operator with kernel $\mathcal G_\hyp$ is $4\pi\Delta_\hyp^{-1}$. The bottom $\lambda_*$ of the
spectrum there, including the continuous spectrum $[\frac14,\infty)$, satisfies
$\lambda_*\ge\frac{975}{4096}$, see Section~\ref{sec:bg-modular}. Hence
\begin{equation}\label{eq:Chyp-rho}
0\le C_\hyp=4\pi\langle F_0,\Delta_\hyp^{-1}F_0\rangle\le\frac{4\pi}{\lambda_*}\,\|F_0\|^2
=\frac{16\pi g^2}{\lambda_*\,\vol(Y)}\int_Y\rho^2\,\mu_\shyp .
\end{equation}

We bound $\int_Y\rho^2\mu_\shyp$ as in \cite[Prop.~3.8]{JKSS}. Let $Y_R$ be as in
Section~\ref{sec:bg-modular}. By Lemma~\ref{lem:bergman-Y},
\[
q(x)\le\frac{\vol(Y)}{4\pi g}\coth^2\Big(\frac R2\Big)=(1+a_N)\Big(1+\frac1{\sinh^2(R/2)}\Big)
\qquad(x\in Y_R),
\]
where $a_N=\vol(Y)/(4\pi g)-1=(n'-2)/(2g)=O_\epsilon(N^{-1/2+\epsilon})$. On
$Y\setminus Y_R$ we use $q\le d_Y$, where $d_Y=O(1)$ uniformly in $N$ by \cite[Prop.~5.4]{JK2009},
see also \cite[\S8]{MvP}. Since $\int_Yq\,\mu_\shyp=1$,
\[
\int_Y\rho^2\,\mu_\shyp=\int_Yq^2\,\mu_\shyp-1\le a_N+\frac{1+a_N}{\sinh^2(R/2)}
+d_Y^2\,\mu_\shyp(Y\setminus Y_R).
\]
With $R=\frac14\log N$, Lemma~\ref{lem:thin-Y}(1) shows that all terms are $O_\epsilon(N^{-1/4+\epsilon})$,
and \eqref{eq:Chyp-rho} with $g^2/\vol(Y)\le Cg$ gives the claim.
\end{proof}

\section{The self-intersection number and the Faltings height}\label{sec:omega}

In this section we study the self-intersection number and the Faltings height of the modular
curves $X_0(N)$, and prove Theorems~\ref{thm:main-omega} and~\ref{thm:main-height}. In
Section~\ref{sec:stable} we also discuss the curves $X_1(N)$ and $X(N)$.

\subsection{The self-intersection number}\label{sec:omega-sub}
We state Theorem~\ref{thm:main-omega} in a more precise form, which gives the three parts of
$\overline\omega^2_{\mathcal X_0(N)}$ in Proposition~\ref{prop:DM} separately.

\begin{theorem}\label{thm:omega}
Let $(N,6)=1$. For every $\epsilon>0$, the analytic part satisfies
\[
\Omega_{\mathrm{an}}(N)=2g\log N-4g\sum_{p\mid N}\frac{p\log p}{p^2-1}
+\big(48\zeta_{\mathbb Q}'(-1)-2\big)\,g+O_\epsilon\big(g\,N^{-1/4+\epsilon}+N^{1/2+\epsilon}\big),
\]
the geometric part satisfies
\[
\Omega_{\mathrm{geo}}(N)=g\log N+g\sum_{p^n\parallel N}\frac{2(p-3)+8p^{1-n}}{p^2-1}\,\log p
+O_\epsilon\big(N^{1/2+\epsilon}\big),
\]
and the height term satisfies $\Omega_{\mathrm{ht}}(N)=O_\epsilon(N^\epsilon)$. Consequently,
\[
\overline\omega^2_{\mathcal X_0(N)}=3g\log N-2g\sum_{p^n\parallel N}\frac{p+3-4p^{1-n}}{p^2-1}\,\log p
+\big(48\zeta_{\mathbb Q}'(-1)-2\big)\,g+O_\epsilon\big(g^{3/4+\epsilon}\big).
\]
\end{theorem}

Theorem~\ref{thm:omega} implies Theorem~\ref{thm:main-omega}.

\begin{proof}[Proof of Theorem~\ref{thm:omega}]
The statement on $\Omega_{\mathrm{geo}}(N)$ is Lemma~\ref{lem:geo}, and the statement on
$\Omega_{\mathrm{ht}}(N)$ is Proposition~\ref{prop:DM}(3), since $\tau(N)^2\log N=O_\epsilon(N^\epsilon)$.

For the analytic part we multiply Proposition~\ref{prop:A-green}, with $\Gamma=\Gamma_0(N)$ and
$\{P_k,P_l\}=\{0,\infty\}$, by $2g(1-g)$, and consider the terms one at a time. We write
$\vol=\vol(Y_0(N))$, and we recall that $p_\Gamma=\varepsilon_\infty(N)=O_\epsilon(N^{1/2+\epsilon})$
and $e_\Gamma=\varepsilon_2(N)+\varepsilon_3(N)=O_\epsilon(N^\epsilon)$. By \eqref{eq:A-GB},
\begin{equation}\label{eq:vg-ratio}
\frac{8\pi g(g-1)}{\vol}=\frac{4g(g-1)}{2g-2+p_\Gamma+S_\Gamma}=2g+O\big(p_\Gamma+e_\Gamma\big).
\end{equation}

We begin with the scattering constant $\mathcal C_{0\infty}$ between the two cusps, which gives the main
contribution. By \eqref{eq:C0inf} and \eqref{eq:vg-ratio},
\[
8\pi g(1-g)\,\mathcal C_{0\infty}=2g\log N-4g\sum_{p\mid N}\frac{p\log p}{p^2-1}
-4g\big(1-\log4\pi-12\zeta_{\mathbb Q}'(-1)\big)+O\big((p_\Gamma+e_\Gamma)\log N\big).
\]

Next we consider the scattering constants involving the other cusps. The sums over $j$ in
Proposition~\ref{prop:A-green} have $2p_\Gamma-2$ terms. By Lemma~\ref{lem:scattering-other} each is $O(\log N/\vol)$, and since
$(g-1)/\vol$ is bounded, their contribution is $O(p_\Gamma\log N)$.

We now turn to the contributions of the elliptic fixed points. By Lemma~\ref{lem:kronecker-elliptic},
\[
4\pi(1-g)\sum_{j=1}^{e_\Gamma}\Big(1-\frac1{m_j}\Big)\big(\mathcal K_0(e_j)+\mathcal K_\infty(e_j)\big)
=O\big(e_\Gamma\log N\big).
\]
By \eqref{eq:A-E} and $m_j\le3$, the terms $\frac1g\int_YE_\Gamma\,\mu_\shyp$ and
$-4\pi S_\Gamma/(g\vol)$ contribute $O(e_\Gamma)$.

It remains to consider the Selberg constant $c_{Y_0(N)}$, the energy constant $C_\hyp$, and the
two terms $-4\pi/\vol$ and $2\log(4\pi)/g$ of Proposition~\ref{prop:A-green}, which do not depend on
the arithmetic of $\Gamma_0(N)$. The Selberg constant contributes $8\pi(1-g)c_{Y_0(N)}/\vol=O(|c_{Y_0(N)}|)$, which is
$O_\epsilon(N^\epsilon)$ by \eqref{eq:cY}. By Proposition~\ref{prop:Chyp}, the energy constant
contributes $O_\epsilon(gN^{-1/4+\epsilon})$. By \eqref{eq:vg-ratio}, the terms $-4\pi/\vol$ and $2\log(4\pi)/g$ contribute
\[
2g(1-g)\Big(-\frac{4\pi}{\vol}+\frac{2\log(4\pi)}g\Big)=2g-4g\log(4\pi)+O\big(p_\Gamma+e_\Gamma\big),
\]
and the term $-4\pi p_\Gamma/(g\vol)$ and the remainder $\mathcal R$ contribute $O(p_\Gamma)$.

The terms $\pm4g\log(4\pi)$ cancel, and the coefficient of $g$ is
$-4+48\zeta_{\mathbb Q}'(-1)+2=48\zeta_{\mathbb Q}'(-1)-2$. All error terms are
$O_\epsilon(gN^{-1/4+\epsilon}+N^{1/2+\epsilon})$, which proves the statement on
$\Omega_{\mathrm{an}}(N)$.

Finally we add the three parts. For each $p^n\parallel N$, the arithmetic terms combine as
\[
-\frac{4p}{p^2-1}+\frac{2(p-3)+8p^{1-n}}{p^2-1}=-2\,\frac{p+3-4p^{1-n}}{p^2-1}.
\]
Since $g\ge N/13$ by \eqref{eq:vol-family}, the error terms are $O_\epsilon(g^{3/4+\epsilon})$.
\end{proof}

\begin{remark}\label{rem:omega-improvement}
Previously, only the leading term of $\overline\omega^2_{\mathcal X_0(N)}$ was known, namely
$3g\log N+o(g\log N)$. This was proved in \cite{AU97,MU98} for squarefree $N$ prime to $6$, and in
\cite{DM} for all $N$ prime to $6$, see also \cite{BBC} for $N=p^2$. For the analytic part, the same
holds for all $N$ by \cite[Thm.~1.2]{MvP}. Theorem~\ref{thm:omega} gives the next two terms, the
arithmetic term, which can be as large as $g\log\log N$, and the term
$(48\zeta_{\mathbb Q}'(-1)-2)g$, with a power-saving error $O_\epsilon(g^{3/4+\epsilon})$. The new
ingredients are Proposition~\ref{prop:Chyp}, Lemma~\ref{lem:kronecker-elliptic}, and the expansion
of the geometric part in Lemma~\ref{lem:geo}. With the bound $C_\hyp=O(g)$ of \cite{MvP}, the
coefficient of $g$ could not be determined.
\end{remark}

\subsection{Faltings height of \texorpdfstring{$J_0(N)$}{J0(N)}}\label{sec:height}\label{sec:height-leading}
In this subsection we prove Theorem~\ref{thm:main-height}. We begin with the archimedean contribution.

\begin{proof}[Proof of Theorem~\ref{thm:main-height}(1)]
The claim is immediate from \eqref{eq:noether-X0} and Theorem~\ref{thm:delta-modular}.
\end{proof}

\begin{remark}\label{rem:leading}
Combining Theorem~\ref{thm:main-height}(1) with \eqref{eq:omega-leading} and
$\sum_{p\mid N}\delta_p\log p=g\log N+o(g\log N)$ recovers \eqref{eq:height-leading}, which is
\cite[Thm.~6.2]{JK2009}. At this order the improvement from $\delta_\Fal(X_0(N))=O(g)$ to
$\delta_\Fal(X_0(N))=Ag+O(g^{1-1/64+\epsilon})$ is not visible, because the error in
\eqref{eq:omega-leading} is $o(g\log N)$. The improvement becomes visible at second order, where it yields the
asymptotic of Theorem~\ref{thm:main-height}(2) for $h_\Fal(J_0(N))$. This improved bound will be
proved below, in the proof of Theorem~\ref{thm:main-height}(2) in Section~\ref{sec:height}, after the
computation of the finite-place contribution.
\end{remark}

We now turn to the Faltings height itself.

\begin{proof}[Proof of Theorem~\ref{thm:main-height}(2)]
We first compute the finite-place contribution. Let $p\mid N$. By the description of the special
fibre in Section~\ref{sec:bg-arakelov}, the number of singular points is
$\delta_p=S'_p+2^{\nu+1}u+3\cdot2^\nu v$, with $S'_p$ as in \eqref{eq:Sp}. Hence
$\delta_p=Q(p-1)/12+O(2^{\omega(N)})$. By \eqref{eq:genus-family}, $Q=d(N)/(p+1)$ and
$d(N)=12g+O(2^{\omega(N)})$ for squarefree $N$, and therefore
\[
\sum_{p\mid N}\delta_p\log p=g\log N-2g\sum_{p\mid N}\frac{\log p}{p+1}+O\big(2^{\omega(N)}\log N\big).
\]
Inserting this and the squarefree case of Theorem~\ref{thm:main-omega} into
Theorem~\ref{thm:main-height}(1) gives
\[
12\,h_\Fal(J_0(N))=4g\log N-4g\sum_{p\mid N}\frac{\log p}{p+1}
+\big(B+48\zeta_{\mathbb Q}'(-1)-2\big)\,g+O_\epsilon\big(g^{1-1/64+\epsilon}\big).
\]
Since $B=-48\zeta_{\mathbb Q}'(-1)-12\log\pi-2\log2+4$, the terms $\pm48\zeta_{\mathbb Q}'(-1)$ cancel, and the
coefficient of $g$ is $2-12\log\pi-2\log2$. Finally,
$\log N-\sum_{p\mid N}\log p/(p+1)=\sum_{p\mid N}\frac p{p+1}\log p$.
\end{proof}

\begin{remark}\label{rem:height}
Previously, only the leading asymptotic $h_\Fal(J_0(N))=\frac g3\log N+o(g\log N)$ of
\cite[Thm.~6.2]{JK2009} was known. Theorem~\ref{thm:main-height}(2) gives the second-order term and the
constant term, with a power-saving error. The leading term agrees with \cite[Thm.~6.2]{JK2009}, since
\[
\sum_{p\mid N}\frac p{p+1}\log p=\log N+O(\log\log N).
\] The error term in
Theorem~\ref{thm:main-height}(2) is determined by that of Theorem~\ref{thm:delta-modular}, whereas Theorem~\ref{thm:main-omega}
has the much smaller error $O(g^{3/4+\epsilon})$. The restriction to squarefree $N$ comes from the
arithmetic Noether formula \eqref{eq:noether-X0}, which requires a semistable model. For
non-squarefree $N$ one has to pass to a semistable model over a number field and compute the
finite-place contribution there, as in \cite{BBC} for $N=p^2$. Theorem~\ref{thm:main-height}(1)
and Theorem~\ref{thm:main-omega} then reduce a second-order asymptotic for the stable Faltings
height of $J_0(N)$ to this computation.
\end{remark}

\begin{remark}\label{rem:hecke}
By \cite[Thm.~1.1]{Ull00},
\[
h_\Fal(J_0(N))=\tfrac12\log|\delta_{\mathbb T}|-\tfrac12\log|\det M_N|-\log\alpha,
\]
where $\delta_{\mathbb T}$ is a discriminant of the Hecke algebra of $J_0(N)$, $M_N$ is the matrix of
Petersson inner products of a basis of eigenforms, and $\alpha$ is a natural number supported on
the primes dividing $2N$. Theorem~\ref{thm:main-height}(2) thus gives second-order information on
$\log|\delta_{\mathbb T}|$, which controls congruences between modular forms, as soon as
$\log|\det M_N|$ is known to the same precision. At leading order the lower bound
$\log|\delta_{\mathbb T}|\ge\frac53g\log N+o(g\log N)$ of \cite[Thm.~6.5]{JK2009} is unchanged.
\end{remark}

\subsection{The curves \texorpdfstring{$X_1(N)$}{X1(N)} and \texorpdfstring{$X(N)$}{X(N)}}\label{sec:stable}
The curves $X_1(N)$ and $X(N)$ do not have semistable models over $\mathbb Z$, and one works with
a semistable model $\mathcal X/\mathcal O_K$ over a number field $K$ and with the stable Faltings
height, as in \cite{Mayer} for $X_1(N)$ and \cite{GvP} for $X(N)$. Every complex embedding of $K$
gives the compact Riemann surface $\Gamma\backslash\mathbb H^*$, with $\Gamma=\Gamma_1(N)$
respectively $\Gamma(N)$.
The arithmetic Noether formula then gives the following result.

\begin{theorem}\label{thm:noether-stable}
Let $X$ be $X_1(N)$ or $X(N)$, with $N$ in the range of \cite{Mayer}, respectively \cite{GvP}, and
put
\[
e(X)=\frac{\overline\omega^2_{\mathcal X/\mathcal O_K}}{[K:\mathbb Q]},\qquad
\Delta_{\mathrm{fin}}(X)=\frac1{[K:\mathbb Q]}\sum_v\delta_v\log\mathrm Nv .
\]
Then, for every $\epsilon>0$,
\[
12\,h_\Fal(J_X)=e(X)+\Delta_{\mathrm{fin}}(X)+B\,g+E_X,
\]
where $B$ is as in Theorem~\ref{thm:main-height}(1) and
\[
E_{X_1(N)}=O_\epsilon\big(g^{1-1/128+\epsilon}\big),\qquad E_{X(N)}=O_\epsilon\big(g^{1-1/66+\epsilon}\big).
\]
\end{theorem}

\begin{proof}
This follows from \eqref{eq:noether-general}, divided by $[K:\mathbb Q]$, and
Theorem~\ref{thm:delta-modular}, applied to $\Gamma=\Gamma_1(N)$, where $g\asymp N^2$, respectively to
$X(N)$.
\end{proof}

\begin{remark}\label{rem:stable-improvement}
Previously, $\delta_\Fal(X_1(N))$ and $\delta_\Fal(X(N))$ were only known to be $O(g)$, see
\cite[Rem.~5.8]{JK2009}. Theorem~\ref{thm:noether-stable} determines the archimedean contribution to
the stable Faltings heights of $J_1(N)$ and $J(N)$ as $Bg$, up to a power-saving error. The leading
asymptotics of $e(X)$ are known from \cite{Mayer} and \cite{GvP}. As for $X_0(N)$, a second-order
asymptotic for the stable Faltings height is therefore equivalent to one for $e(X)$, once
$\Delta_{\mathrm{fin}}(X)$ is evaluated.
\end{remark}

\section{The Zhang--Kawazumi invariant}\label{sec:phi}

Let $X$ be a compact Riemann surface of genus $g\ge2$, and let $\omega_1,\dots,\omega_g$ be an
orthonormal basis of $H^0(X,\Omega^1)$ for $\langle\omega,\eta\rangle=\frac i2\int_X\omega\wedge\bar\eta$. Note that the normalization of the inner product in \cite{Zha10} differs by a factor of 2; that is why in our normalization the constants are different. Recall that the canonical (Arakelov) measure is $\mu_{\rm can}=\frac{i}{2g}\sum_{k=1}^g\omega_k\wedge\bar\omega_k$. It is a smooth positive measure of total mass $1$, independent of the basis.

The Zhang--Kawazumi invariant $\phi_{\mathrm{ZK}}(X)$ was introduced in \cite{Kaw08,Zha10}. It is a
positive real number that depends only on the complex structure of $X$
\cite[Prop.~2.5.3]{Zha10}, \cite[Cor.~1.2]{Kaw08}. In \cite[Prop.~2.5.3]{Zha10} it is given in spectral
form,
\[
\phi_{\mathrm{ZK}}(X)=\sum_{\ell\ge1}\frac2{\widetilde \lambda_\ell}\sum_{m,n=1}^g\Big|\int_X \widetilde\varphi_\ell\,
\frac i2\,\omega_m\wedge\bar\omega_n\Big|^2,
\]
where $\{\widetilde\varphi_\ell\}$ is an orthonormal basis of real eigenfunctions in $L^2(X,\mu_\can)$ of the
Laplacian $\Delta_\can$ of the canonical metric\footnote{We follow the terminology of \cite{Fal84}.
The Arakelov metrics are the hermitian metrics on the line bundles $\mathcal O_X(P)$, $P\in X$, defined
through the Arakelov--Green's function, whose curvature form is $\mu_\can$, and the induced metric on
$\Omega^1_X$, whose curvature form is $(2g-2)\mu_\can$. The canonical measure $\mu_\can$ itself is
induced from the flat metric on the Jacobian of $X$ via the Abel--Jacobi map, in the sense that the
pullback of the flat K\"ahler form equals $g\,\mu_\can$.}, that is, the Riemannian metric in the conformal class
of $X$ whose volume form is $\mu_\can$, with eigenvalues $0<\widetilde\lambda_1\le\widetilde\lambda_2\le\dots$, normalized
as in \cite{Zha10} (meaning that $\widetilde\lambda_\ell=\frac{\Lambda_\ell}{2\pi}$, where $\Lambda_\ell$ are the eigenvalues of the
positive Laplacian of the conformal metric whose area form is $\mu_{\rm can}$). The canonical metric is well defined, since $\mu_\can$ is smooth and positive.

Equivalently, see the proof of \cite[Prop.~2.5.3]{Zha10} and \cite[Prop.~5.1]{dJ16},
\begin{equation}\label{eq:phiZK-def}
\phi_{\mathrm{ZK}}(X)=-\int_{X\times X}g_\mathrm{Ar}(x,y)\,c_1(\overline{\mathcal O}(\Delta))^2,
\end{equation}
where $g_\mathrm{Ar}$ is the Arakelov--Green's function, normalized so that
$g_\mathrm{Ar}(x,y)+\log|z(x)-z(y)|$ is bounded near the diagonal and $\int_X g_{\rm Ar}(x,y)\mu_{\rm can}(y)=0$, and
\[
c_1(\overline{\mathcal O}(\Delta))=p_1^*\mu_\can+p_2^*\mu_\can
-\frac i2\sum_{k=1}^g\big(p_1^*\omega_k\wedge p_2^*\bar\omega_k+p_2^*\omega_k\wedge p_1^*\bar\omega_k\big)
\]
is the first Chern form of the line bundle $\mathcal O(\Delta)$ on $X\times X$ associated to the
diagonal $\Delta$, equipped with the metric $\|1\|(x,y)=\exp(-g_\mathrm{Ar}(x,y))$. Here
$p_1,p_2\colon X\times X\to X$ are the projections onto the first and the second factor, and $p_j^*$
denotes the pullback of forms. In \cite[(3.5)]{Wil26} the integral \eqref{eq:phiZK-def} is
rewritten in terms of the orthogonal projectors onto the lines in $\mathbb C^g$ spanned by the
evaluations of $\omega_1,\dots,\omega_g$ at the points of $X$, which leads to the uniform lower bound of
\cite{Wil26}. Moreover, from the uniqueness of the canonical Green's function, in view of the normalization that $\mathcal{G}_\can(x,y) + \log|z(x)-z(y)|^2$ is bounded near the diagonal ($z$ is the local coordinate) we have that $g_{\rm Ar}=\frac{1}{2}\mathcal{G}_\can$.

We now give another formulation of \eqref{eq:phiZK-def}, in terms of the hyperbolic metric and the
Bergman kernel of holomorphic $1$-forms, which is adapted to the large genus asymptotics. We equip $X$
with its hyperbolic metric, and write
\[
b(x,y)=\sum_{k=1}^g\omega_k(x)\otimes\overline{\omega_k(y)},\qquad
|b(x,y)|^2=\sum_{k,l=1}^g\langle\omega_k(x),\omega_l(x)\rangle_\hyp\,
\overline{\langle\omega_k(y),\omega_l(y)\rangle_\hyp},
\]
so that $|b(x,x)|=\mathcal B(x)$ is the Bergman kernel of \cite[\S3.2]{JKSS}. The canonical measure is
the restriction of $b$ to the diagonal, in the sense that
\begin{equation}\label{eq: g can as B hyp}
g\,\mu_\can(x)=\frac i2\sum_{k=1}^g\omega_k(x)\wedge\overline{\omega_k(x)}=\mathcal B(x)\,\mu_\hyp(x).
\end{equation}
The off-diagonal values of $b$ are not determined by $\mu_\can$, but $|b(x,y)|^2$ is controlled by it.
Namely,
\begin{equation}\label{eq:b-props}
\int_{y\in X}|b(x,y)|^2\,\mu_\hyp(x)\,\mu_\hyp(y)=g\,\mu_\can(x),\qquad
|b(x,y)|^2\,\mu_\hyp(x)\,\mu_\hyp(y)\le g^2\,\mu_\can(x)\,\mu_\can(y).
\end{equation}
Equivalently, $\int_X|b(x,y)|^2\mu_\hyp(y)=\mathcal B(x)$ and $|b(x,y)|^2\le\mathcal B(x)\mathcal B(y)$. The
first identity follows from the orthonormality of the $\omega_k$, and the second from the
Cauchy--Schwarz inequality. In other words, the measure $|b(x,y)|^2\mu_\hyp(x)\mu_\hyp(y)$ on $X\times X$
has both marginals equal to $g\,\mu_\can$, and is dominated by the product measure
$g^2\,\mu_\can(x)\,\mu_\can(y)$, in the sense that it assigns to every Borel set at most the mass
assigned by the latter. Moreover, if $\mathcal B(x)>0$,  let $\omega_x$ be the \emph{extremal form of norm one at $x$}: the holomorphic $1$-form with $\|\omega_x\|=1$ and $|\omega_x(x)|^2_{\rm hyp}=\mathcal B(x)$.  Explicitly, if $\omega_k=h_k\,dz$ near $x$, then
$\omega_x=\bigl(\sum_k|h_k(x)|^2\bigr)^{-1/2}\sum_j\overline{h_j(x)}\,\omega_j$ (see the proof of \cite[Lemma 3.5]{JKSS}).  In a local chart $\omega_x$ has coefficients proportional to $\overline{h_k(x)}$, the complex conjugates of the values of the $\omega_k$ at $x$, and therefore
\begin{equation}\label{eq:b-extremal}
|b(x,y)|^2=\mathcal B(x)\,|\omega_x(y)|_\hyp^2\qquad(y\in X).
\end{equation}

\subsection{An integral formula}

Now, we are ready to write \eqref{eq:phiZK-def} in terms of the data attached to the hyperbolic metric.

\begin{lemma}\label{lem:phi-integral}
Let $\mathcal G_\can$ and $\mathcal G_\hyp$ be the canonical and the hyperbolic Green's functions of
$X$, normalized as in Section~\ref{sec:green}. Then
\begin{align*}
\phi_{\mathrm{ZK}}(X)&=\int_{X\times X}\mathcal G_\can(x,y)\,|b(x,y)|^2\,\mu_\hyp(x)\,\mu_\hyp(y)\\
&=\int_{X\times X}\mathcal G_\hyp(x,y)\,|b(x,y)|^2\,\mu_\hyp(x)\,\mu_\hyp(y)-\frac{C_\hyp}{4g},
\end{align*}
where $C_\hyp$ is the energy constant \eqref{eq:A-notation} of $X$.
\end{lemma}

\begin{proof}
Our starting point is \eqref{eq:phiZK-def}. The form $c_1(\overline{\mathcal O}(\Delta))^2$ is the sum of $2\,p_1^*\mu_\can\wedge p_2^*\mu_\can$
and the square of the mixed term, since all other products contain three differentials in one
variable. In a local chart, with $\omega_k=h_k\,dz$, the square of the mixed term equals
$-2\,\big|\sum_kh_k(z)\overline{h_k(w)}\big|^2\,\frac{i}{2}dz\wedge d\bar z\,\frac{i}{2}dw\wedge d\bar w=-2\,|b(x,y)|^2\mu_\hyp(x)\mu_\hyp(y)$.

Since $\int_Xg_\mathrm{Ar}(x,y)\,\mu_\can(x)=0$ and $g_\mathrm{Ar}=\frac12\mathcal G_\can$, the first
identity follows from \eqref{eq:phiZK-def}.

For the second, we use
$\mathcal G_\can(x,y)=\mathcal G_\hyp(x,y)-\phi(x)-\phi(y)$, where by \cite{JK06}
\[
\phi(x)=\int_X\mathcal G_\hyp(x,\zeta)\,\mu_\can(\zeta)-\frac12\int_{X\times X}\mathcal G_\hyp\,\mu_\can\,\mu_\can .
\]
By \eqref{eq:b-props}, we have
$$
\int_{X\times X}\mathcal \phi(x)\,|b(x,y)|^2\,\mu_\hyp(x)\,\mu_\hyp(y)=g\int_X \phi(x)\mu_\can(x)=\frac{g}{2}\int_{X\times X}\mathcal G_\hyp\,\mu_\can\,\mu_\can,
$$
where we used that $\mu_\can$ has total mass one.

Therefore,
\begin{multline}\label{eq: can in terms of hyp 2}
\int_{X\times X}\mathcal G_\can(x,y)\,|b(x,y)|^2\,\mu_\hyp(x)\,\mu_\hyp(y)=\\=\int_{X\times X}\mathcal G_\hyp(x,y)\,|b(x,y)|^2\,\mu_\hyp(x)\,\mu_\hyp(y) - g\int_{X\times X}\mathcal G_\hyp\,\mu_\can\,\mu_\can.
\end{multline}
Since $\mu_\can=\frac1g\mathcal B\,\mu_\hyp =\frac{\rho+1}{\vol(X)}\mu_\hyp$ and $\Delta F=\frac{2g}{\vol(X)}\rho$, using that  $\mathcal G_\hyp$ annihilates constants we get
\begin{align*}
g\int_{X\times X}\mathcal G_\hyp\,\mu_\can\,\mu_\can&= g\int_{X\times X}\frac{\rho}{\vol(X)}\frac{\rho}{\vol(X)}\mu_\hyp\mu_\hyp\\ &=\frac1{4g}\int\!\!\int\mathcal G_\hyp\,\Delta F\,\Delta F\,\mu_\hyp\,\mu_\hyp=\frac{C_\hyp}{4g}.
\end{align*}
Inserting this into \eqref{eq: can in terms of hyp 2} yields the second identity.
\end{proof}

\begin{remark}\label{rem:phi-kernel}
Put $k(x,y)=|b(x,y)|^2/(\mathcal B(x)\mathcal B(y))$. This function depends only on the complex structure
of $X$, satisfies $0\le k\le1$ and $k(x,x)=1$, and is the squared cosine of the angle between the
evaluation functionals at $x$ and $y$. Since $\mathcal B\mu_\hyp=g\mu_\can$, the first identity of
Lemma~\ref{lem:phi-integral} reads
\[
\phi_{\mathrm{ZK}}(X)=g^2\int_{X\times X}\mathcal G_\can(x,y)\,k(x,y)\,\mu_\can(x)\,\mu_\can(y).
\]
Since $k(x,y)$ is the trace of the product of the projectors at $x$ and $y$, this is equivalent to
\cite[(3.5)]{Wil26}. Geometrically, these projectors are the points of the canonical curve: let
$\kappa\colon X\to\mathbb P^{g-1}$, $x\mapsto[\omega_1(x):\dots:\omega_g(x)]$, be the canonical map, which is
well defined since the holomorphic $1$-forms have no common zero. Then
$k(x,y)=\cos^2d_{\mathrm{FS}}(\kappa(x),\kappa(y))$, where $d_{\mathrm{FS}}$ is the Fubini--Study distance,
so that
\[
\phi_{\mathrm{ZK}}(X)=g^2\int_{X\times X}\mathcal G_\can(x,y)\,\cos^2d_{\mathrm{FS}}\big(\kappa(x),\kappa(y)\big)\,
\mu_\can(x)\,\mu_\can(y).
\]
Thus $\phi_{\mathrm{ZK}}(X)$ measures how the canonical curve $\kappa(X)$ sits in $\mathbb P^{g-1}$,
weighted by the canonical Green's function. Note also that $g\,\mu_\can$ is the pullback of the flat
K\"ahler form under the Abel--Jacobi map, and that $\kappa$ is the Gauss map of the Abel--Jacobi curve. Thus $\phi_{\mathrm{ZK}}(X)$ is the energy of the canonical measure with respect
to $\mathcal G_\can$, weighted by $k$. The weight $1$ would give $0$, since $\mathcal G_\can$ integrates to
zero against $\mu_\can$.
\end{remark}

\begin{remark}\label{rem:phi-normalization}
The first identity of Lemma~\ref{lem:phi-integral} agrees with the expression
\[
\phi_{\mathrm{ZK}}=-\frac14\int_{X^2}|\nu(x,y)|^2\,\mathcal G(x,y)
\]
of \cite[(4.34)]{DGP18}, where
$\mathcal G(x,y)+\log|z(x)-z(y)|^2$ is bounded near the diagonal and $\nu(x,y)=\sum_k\omega_k(x)\wedge\bar\omega_k(y)$,
since $\nu\wedge\bar\nu=-4\,|b(x,y)|^2\mu_\hyp(x)\mu_\hyp(y)$. With this normalization, a genus-two surface
degenerating to a non-separating node satisfies $\phi_{\mathrm{ZK}}=\frac\pi6t+O(1)$, where
$e^{-2\pi t}$ is the absolute value of the degeneration parameter \cite[(3.16)]{DGP18}, in accordance
with the asymptotic $\phi_{\mathrm{ZK}}\sim-\frac{g-1}{6g}\log|\cdot|$ of \cite{dJ14}. This confirms
the normalization used in Theorem~\ref{thm:phi}.
\end{remark}

\begin{lemma}\label{lem:local-constant}
\begin{itemize}
\item[(i)] For $0<s<1$ let $D_s$ be the hyperbolic disc about $x$ of radius $R$ with
$\tanh(R/2)=s$. Let $\psi_s$ be the extremal form of norm one for the evaluation at $x$ on $D_s$, that is, the holomorphic
$1$-form of norm one on $D_s$ for which $|\psi_s(x)|_\hyp =|\psi_s(x)|{\rm Im}(x)$ is maximal on $D_s$. It satisfies
$|\psi_s(y)|^2_\hyp\,\mu_\hyp(y)=(\pi s^2)^{-1}dA(w)$ in the disc model $w$ centred at $x$, and
\begin{equation}\label{eq:ce-limit}
\int_{D_s}G\,|\psi_s|^2_\hyp\,\mu_\hyp=\frac1{\pi s^2}\int_{|w|<s}G\,dA(w)
\end{equation}
for every radial function $G$, where $A(w)=\frac{i}{2}dw\wedge d\bar w$.

\item[(ii)] Let $b_{\mathbb H}$ be the Bergman kernel of the Hilbert space of square-integrable holomorphic $1$-forms on
$\mathbb H$. Then $|b_{\mathbb H}(x,y)|^2=\big(16\pi^2\cosh^4(d(x,y)/2)\big)^{-1}$, and
\[
\int_{\mathbb H}|b_{\mathbb H}(x,y)|_\hyp^2\,\mu_\hyp(y)=\int_{\mathbb H}g_{\mathbb H}(x,y)\,
|b_{\mathbb H}(x,y)|_\hyp^2\,\mu_\hyp(y)=\frac1{4\pi},
\]
where $g_{\mathbb H}(x,y)=-\log\tanh^2(d(x,y)/2)= \log(1+u(z,w)^{-1})$ is the free-space Green's function.
\end{itemize}
\end{lemma}

\begin{proof}
\noindent
(i) In the disc model, holomorphic $1$-forms $h(w)\,dw$ on $\{|w|<s\}$ with
$\frac i2\int|h|^2dw\wedge d\bar w<\infty$ form the Bergman space of the disc, whose reproducing
kernel at $0$ is the constant $1/(\pi s^2)$. Hence the maximising form is $\psi_s=e^{i\theta}(\pi s^2)^{-1/2}dw$, $\theta\in(-\pi,\pi]$, which yields
\eqref{eq:ce-limit}.

\noindent
(ii) The Bergman kernel on the unit disc is $(\pi)^{-1}dw\otimes d\bar w'/(1-w\bar w')^2$. Transporting it by conformal equivalence to $\mathbb H$ gives the kernel $-(\pi)^{-1}dw\otimes d\bar w'/(w-\bar w')^2$. Therefore,
$$
|b_{\mathbb H}(x,y)|_\hyp^2= \frac{({\rm Im}(x))^2({\rm Im}(y))^2}{\pi^2|x-\bar y|^4}.
$$
Using that $|x-\bar y|^2= 4{\rm Im}(x){\rm Im}(y)\cosh^2(d(x,y)/2)$ we get $|b_{\mathbb H}(x,y)|^2=\big(16\pi^2\cosh^4(d(x,y)/2)\big)^{-1}$.

In polar coordinates on $\mathbb H$ we have
$$\int_{\mathbb H}|b_{\mathbb H}|_\hyp^2\mu_\hyp=\int_0^\infty\frac{2\pi\sinh r}{16\pi^2\cosh^4(r/2)}dr=\frac1{4\pi},$$
and with $u=\tanh(r/2)$,
\[
\int_{\mathbb H}g_{\mathbb H}\,|b_{\mathbb H}|_\hyp^2\,\mu_\hyp=\frac1{8\pi}\int_0^1(-2\log u)\,4u\,du=\frac1{4\pi}.
\qedhere
\]
\end{proof}

\subsection{Benjamini--Schramm families}

In this section we determine asymptotics of the Zhang-Kawazumi invariant for a sequence of compact hyperbolic Riemann surfaces of genus $g_n\to\infty$ which
satisfies the conditions \textup{(H1)}, \textup{(H2)} and \textup{(BS)} of \cite{JKSS}. Namely, we study a sequence $\{X_n\}$ of compact hyperbolic Riemann surfaces satisfying the following conditions:

\noindent
\textbf{(H1)} \textbf{Uniform spectral gap.} There is $c_0>0$ with $\lambda_1(X_n)\ge c_0$ for all $n$.

\noindent
\textbf{(H2) Uniform discreteness.} There is $\rho_0>0$ with $\sys(X_n)\ge2\rho_0$ for all
$n$. Equivalently $\InjRad_{X_n}(x)\ge\rho_0$ for all $n$ and all $x\in X_n$.

\noindent
\textbf{(BS) Benjamini--Schramm convergence to $\mathbb H$.} For every $R>0$,
\[
\nu_n(R):=\vol_{\hyp}\big(\{x\in X_n:\InjRad_{X_n}(x)<R\}\big)/\vol_{\hyp}(X_{n})\longrightarrow 0
\qquad(n\to\infty).
\]

\begin{theorem}\label{thm:phi}
Let $\{X_n\}$ be a sequence of compact hyperbolic Riemann surfaces of genus $g_n\to\infty$ which
satisfies the conditions \textup{(H1)}, \textup{(H2)} and \textup{(BS)}. Then
\[
\phi_{\mathrm{ZK}}(X_n)=g_n+o(g_n).
\]
In particular $\phi_{\mathrm{ZK}}(X_0(N))=g+o(g)$ as $N\to\infty$, and the same holds for $X(N)$, for
all congruence subgroups of $\Gamma_0(N)$, and for congruence towers of Shimura curves.
\end{theorem}

\begin{proof}
We write $X=X_n$, $g=g_n$, $\mu=\mu_\hyp$, $\vol=\vol(X)=4\pi(g-1)$, and $C$ for different constants depending only on $c_0$ and $\rho_0$. By (H2) and \cite[Lemma~3.6]{JKSS}, $\mathcal B\le C$ on $X$.
By \cite[Prop.~3.8]{JKSS} and (BS), $\int_X\rho^2\mu_\shyp\to0$, and as in the proof of
Proposition~\ref{prop:Chyp} this gives $C_\hyp/g\le C\int_X\rho^2\mu_\shyp\to0$. By Lemma~\ref{lem:phi-integral} it suffices to show that
\[
M:=\int_{X\times X}\mathcal G_\hyp(x,y)\,|b(x,y)|^2\,\mu_\hyp(x)\,\mu_\hyp(y)=g+o(g).
\]

Let $\{\varphi_k\}$ be an orthonormal basis of eigenfunctions of $\Delta_\hyp$ on $X$ with
eigenvalues $0=\lambda_0<\lambda_1\le\dots$ and for each $k\geq 1$ let
$$
Q_k=\int_{X\times X}\varphi_k(x)\varphi_k(y)|b(x,y)|^2\mu(x)\mu(y)
=\sum_{l,m=1}^g \Big|\int_X\varphi_k\,\langle\omega_l,\omega_m\rangle_\hyp\,\mu\Big|^2\ge0.
$$
Since
$\mathcal G_\hyp(x,y)=4\pi\int_0^\infty(K_X(t;x,y)-1/\vol)\,dt$ and $K_X(t;x,y)=\sum_ke^{-\lambda_kt}\varphi_k(x)\varphi_k(y)$, using non-negativity of $Q_k$ we get, by applying Tonelli's theorem that
\[
M=4\pi\sum_{k\ge1}\frac{Q_k}{\lambda_k} \text{   and   }\quad \sum_{k\geq 1} Q_k=\int_X\mathcal B^2\mu\le C\vol.
\]
 Fix $T\ge1$ and write
$$
M=\int_{X\times X} (\mathcal K_T(x,y) + \mathcal K_T^C(x,y)) \,|b(x,y)|^2\,\mu_\hyp(x)\,\mu_\hyp(y) = M_T+M_T^C
$$
where
$$
\mathcal K_T(x,y)= 4\pi\int_0^T(K_X(t;x,y)-1/\vol)\,dt
$$
and
$$
\mathcal K_T^C(x,y)= 4\pi\int_T^\infty(K_X(t;x,y)-1/\vol)\,dt=4\pi \sum_{k\geq 1}e^{-\lambda_k T} \frac{\varphi_k(x)\varphi_k(y)}{\lambda_k}.
$$
By (H1), using the bound for the sum of $Q_k$ we get
\begin{equation}\label{eq. mtc bound}
M_T^C\leq 4\pi c_0^{-1}e^{-c_0T}\sum_kQ_k\le Cg\,e^{-c_0T}.
\end{equation}
Now we study
\begin{align*}
M_T=\int_X\Big(\int_X\mathcal K_T^\ast(x,y)\,|b(x,y)|^2\mu(y)\Big)\mu_\hyp(x)-\frac{4\pi T}{\vol}\int_X\mathcal B(x)\,\mu_\hyp(x) = M_T^\ast-\frac{4\pi T g}{\vol} ,
\end{align*}
where we used that  $\mathcal B(x)\mu_\hyp(x) = g\mu_\can(x)$ and
$$
\mathcal K_T^\ast(x,y)=4\pi\int_0^T K_X(t;x,y)\,dt.
$$

Unfolding, we have that
$$\mathcal K_T^\ast(x,y)=\sum_{\gamma\in \Gamma} 4\pi\int_0^TK_{\mathbb H}(t;d(\tilde x,\gamma\tilde y))\,dt =  \sum_{\gamma\in \Gamma}  G_T(d(\tilde x,\gamma\tilde y)),$$
so that
\begin{equation}\label{eq: int of K T ast}
\int_X\mathcal K_T^\ast(x,y)|b(x,y)|^2\mu_\hyp(y)=\int_{\mathbb H}G_T(d(\tilde x,\tilde y))\,|\tilde b(x,\tilde y)|^2\,\mu_\hyp(\tilde y),
\end{equation}
where $\tilde x, \tilde y$ are lifts of $x,\, y$ and  $\tilde b(x,\cdot)$ is the lift of $b(x,\cdot)$ to $\mathbb H$. Note that $0\le G_T(r)\le g_{\mathbb H}(r)$ for all $r=d(x,y)\geq 0$
and $\int_{\mathbb H}G_T (d(z,w))\,\mu_\hyp(w)=4\pi T$.

Fix $R\ge1$ and let $X^{\mathrm{th}}=\{x:\InjRad_X(x)\ge R\}$, so that
$\mu_\shyp(X\setminus X^{\mathrm{th}})=\nu_X(R)$. For $x\notin X^{\mathrm{th}}$ we use
$|\tilde b (x,x)|^2 \le  \mathcal B(x)^2 $, and apply \cite[Lemma 3.7]{JKSS} together with (H2) to get that
$$
|\tilde b (x,x)|^2\le \mathcal B(x)^2  \le \frac{1}{4\pi\tanh^2(\InjRad_X(x)/2)}\le C.
$$
From $|b(x,y)|^2\leq \mathcal B(x)\mathcal B(y)$, we also get that $|\tilde b (x,y)|^2\le C$, so that the integral of \eqref{eq: int of K T ast} along points $x\notin X^{\mathrm{th}}$ with respect to $\mu_\hyp(x$) is at most $4\pi CT$. These points contribute $O(T\vol\,\nu_X(R))$ to  $M_T^\ast$.

In order to evaluate the main contribution to $M_T^\ast$ it remains to study the integral of \eqref{eq: int of K T ast} along $x\in X^{\mathrm{th}}$. For $x\in X^{\mathrm{th}}$, the ball $B(\tilde x,R)$ embeds in $X$. We have that
\begin{multline} \label{eq: thik part}
\int_{X}\mathcal K_T^\ast(x,y)|b(x,y)|^2\mu_\hyp(y)= \\ = \int_{d(\tilde x,\tilde y)>R}G_T(d(\tilde x,\tilde y))|\tilde b(x,\tilde y)|^2\,\mu_\hyp(\tilde y) + \int_{B(\tilde x, R)}G_T(d(\tilde x,\tilde y))\,|\tilde b(x,\tilde y)|^2\mu_\hyp(\tilde y).
\end{multline}
For fixed $T$, in view of the bound $|\tilde b (x,\tilde y)|^2\le C$ we have that $\eta(R,T):=\int_{d(\tilde x,\tilde y)>R}G_T(d(\tilde x,\tilde y))|\tilde b (x,\tilde y)|^2\,\mu(\tilde y)\to 0$, as $R\to\infty$.

Inside the ball $B(\tilde x,R)$ we use \eqref{eq:b-extremal} and study
\begin{equation}\label{eq. prep}
 \int_{B(\tilde x, R)}G_T(d(\tilde x,\tilde y))\,\mathcal B(x)|\omega_x(\tilde y)|_\hyp^2 \mu_\hyp(\tilde y).
\end{equation}
The restriction $f$ of
$\omega_x$ to the embedded ball is a holomorphic form of norm at most one on the disc $D_s$,
$s=\tanh(R/2)$, with $|f(x)|^2_\hyp=\mathcal B(x)$. Let $k_s=(4\pi s^2)^{-1}$ be the value at $x$ of
the reproducing kernel of $D_s$, so that $\mathcal B(x)\le k_s$ by \cite[Lemma~3.5]{JKSS}. Choosing the phase $\theta\in (-\pi,\pi]$ of $\psi_s= e^{i\theta}(\pi s^2)^{-1/2}d\omega $ so that $\langle f,\psi_s\rangle=\sqrt{\mathcal B(x)/k_s}\ge0$, we obtain
\[
\|f-\psi_s\|^2_{L^2(D_s)}\le2\Big(1-\sqrt{\mathcal B(x)/k_s}\Big)\le2\Big(1-\frac{\mathcal B(x)}{k_s}\Big),
\]
where we used that $\psi_s$ has norm $1$ and $f$ has norm at most $1$ and the norm stems from the inner product on $1$-forms.

Since $|f(y)|^2_\hyp =\mathcal B(y)\le C$, $|\psi_s(y)|^2_\hyp\le C$ and $\int_{\mathbb H}g_{\mathbb H}^2(d(x,y))\mu_\hyp(y) <\infty$, the
Cauchy--Schwarz inequality gives
\[
\Big|\int_{D_s}G_T(d(x,y))\,\big(|f(y)|_\hyp^2-|\psi_s(y)|_\hyp^2\big)\mu_\hyp(y)\Big|\le C\Big(1-\frac{\mathcal B(x)}{k_s}\Big)^{1/2}.
\]
Therefore, for $x\in X^{{\rm th}}$, the error introduced when replacing the restriction $f$ of $\omega_x$ in \eqref{eq. prep} by $\psi_s$ is at most $O((1-\mathcal B(x)/k_s)^{1/2})$.  Hence, for these $x$ the integral on the left-hand side of \eqref{eq: thik part} equals
$$
\mathcal B(x)c(s,T) + \eta(R,T) + O\big((1-\mathcal B(x)/k_s)^{1/2}\big),
$$
where we put $c(s,T)=\int_{D_s}G_T(d(x,y))|\psi_s(y)|^2_\hyp\mu_\hyp(y)$. Thus, by integrating the left-hand side of \eqref{eq: thik part} over $X^{{\rm th}}$, and recalling that the contribution of $x \notin X^{{\rm th}}$ to $M_T^\ast$ is $O(T\vol \nu_X(R))$, we have that
$$
M_T^\ast= c(s,T)\int_{X^{{\rm th}}}\mathcal{B}(x)\mu_\hyp(x)+ O(\vol \, \eta(R,T) + T\vol\; \nu_X(R)) + O\big(\int_{X^{{\rm th}}}(1-\mathcal B(x)/k_s)^{1/2}\mu_\hyp(x)\big).
$$

By the Cauchy--Schwarz inequality and $1-\mathcal B/k_s\ge0$ on $X^{\mathrm{th}}$,
\[
\int_{X^{\mathrm{th}}}\Big(1-\frac{\mathcal B}{k_s}\Big)^{1/2}\mu
\le\vol^{1/2}\Big(\vol-\frac{g+O(\vol\,\nu_X(R))}{k_s}\Big)^{1/2}
\le C\vol\big(1-s^2+\nu_X(R)\big)^{1/2},
\]
since $g/k_s=4\pi s^2g\ge s^2\vol$. Finally, 
$$\int_{X^{\mathrm{th}}}\mathcal B(x)\,\mu_\hyp(x)=g\int_X d\mu_\can(x) + O(\vol\,\nu_X(R))=g+O(\vol\,\nu_X(R)),$$
hence
$$
M_T^\ast=c(s,T)\cdot g + O(\vol(1-s^2+\nu_X(R))^{1/2} + \vol\,\nu_X(R)(1+T)+ \vol \, \eta(R,T)).
$$
Given that $\vol/g\leq C$, in view of $M_T=M_T^\ast-4\pi Tg/\vol$, using $M=M_T+M_T^C$ together with \eqref{eq. mtc bound} we get
\begin{equation}\label{eq. prefinal bound}
\Big|\frac Mg-c(s,T)\Big|\le C\Big(e^{-c_0T}+T\nu_X(R)+\eta(R,T)+\big(e^{-R}+\nu_X(R)\big)^{1/2}+\frac Tg\Big).
\end{equation}
Let $n\to\infty$, so that $\nu_{X_n}(R)\to0$ by (BS) and $T/g_n\to0$. Then let $R\to\infty$, so that
$s\to1$, and finally $T\to\infty$. By \eqref{eq:ce-limit} and monotone convergence,
$$c(s,T)=\frac{1}{\pi s^2} \int_{|w|<s}G_{T}(d(0,w))\,dA(w) \to\frac1\pi\int_{|w|<1} (-\log|w|^2)\,dA(w)=1,$$
which is Lemma~\ref{lem:local-constant}. Hence $M/g_n\to1$, as $n\to\infty$.

The modular curves and the Shimura curves satisfy (H1), (H2) and (BS) by \cite[Thms.~1.2 and~1.4,
Sect.~6]{JKSS}, and $\phi_{\mathrm{ZK}}$ depends only on the complex structure.
\end{proof}

\begin{remark}\label{rem:phi-coefficient}
The coefficient $1$ in Theorem~\ref{thm:phi} has a simple origin. The proof shows that
$\phi_{\mathrm{ZK}}(X)$ is asymptotic to $\vol(X)\int_{\mathbb H}g_{\mathbb H}(x,y)\,|b_{\mathbb H}(x,y)|^2\,\mu_\hyp(y)$,
and by Lemma~\ref{lem:local-constant} this integral equals $\frac1{4\pi}$, which is also the total mass
$\int_{\mathbb H}|b_{\mathbb H}(x,y)|^2\mu_\hyp(y)=\mathcal B_{\mathbb H}$. Equivalently,
\[
\int_{\mathbb H}\big(g_{\mathbb H}(x,y)-1\big)\,|b_{\mathbb H}(x,y)|^2\,\mu_\hyp(y)=0,
\]
which in the disc model is the identity $\frac1\pi\int_{|w|<1}(-\log|w|^2)\,dA(w)=1$. Thus
\[
\phi_{\mathrm{ZK}}(X)\sim\frac{\vol(X)}{4\pi}=-\frac{\chi(X)}2,
\]
so that in large genus the Zhang--Kawazumi invariant is asymptotically half the absolute value of the
Euler characteristic, the hyperbolic plane contributing exactly $1$ for each area $4\pi$.
\end{remark}

\begin{corollary}\label{cor:phi-random}
Let $X$ be a Weil--Petersson random surface of genus $g$, or a uniformly random cover of degree $n$
of a fixed compact hyperbolic surface. Then $\phi_{\mathrm{ZK}}(X)/g\to1$ in probability as $g\to\infty$,
respectively $n\to\infty$.
\end{corollary}

\begin{proof}
The proof of Theorem~\ref{thm:phi} gives, for every compact hyperbolic surface $X$ with
$\lambda_1(X)\ge c_0$ and $\sys(X)\ge2\rho_0$, and for all $R,T\ge1$,
\[
\Big|\frac{\phi_{\mathrm{ZK}}(X)}g-1\Big|\le C\Big(e^{-c_0T}+T\nu_X(R)+\eta(R,T)+\big(e^{-R}+\nu_X(R)\big)^{1/2}
+\frac Tg+\int_X\rho^2\mu_\shyp\Big)+|c(s,T)-1|,
\]
with $C$ depending only on $c_0$ and $\rho_0$, and with $\int_X\rho^2\mu_\shyp$ bounded in terms of $c_0$,
$\rho_0$, $R$ and $\nu_X(R)$ by \cite[Prop.~3.8]{JKSS}. As in \cite[\S4.3]{JKSS}, for every $\eta>0$ there
are $c_0,\rho_0>0$ such that $\lambda_1(X)\ge c_0$ and $\sys(X)\ge2\rho_0$ with probability at least
$1-\eta$ for all large $g$, respectively $n$, and $\nu_X(R)\to0$ in probability for every fixed $R$.
Choosing first $T$ and $R$ large, the claim follows.
\end{proof}

In the next corollary we prove analogous result for a Brooks--Makover sequence $\{S_n^C\}$ of compact hyperbolic surfaces. These are defined in \cite{BM} by choosing for each $n$, a uniformly random (connected, oriented) $3$-regular graph  $(G_n,O)$ with $2n$ vertices. The corresponding ideal triangles are glued to a cusped surface, and $S_n^C=S_n^C(G_n,O)$ is its conformal compactification with the uniformizing hyperbolic metric. The resulting probability measure is $\mathbb P_n$ and the genus $g_n$ is random.

\begin{corollary}\label{cor:BM}
Let $\{S_n^C\}$ be a Brooks--Makover sequence of compact hyperbolic surfaces of genus $g_n\ge2$.  Then $\frac{\phi_{\rm ZK}(S_n^C)}{g_n}\longrightarrow1\qquad\text{in probability as }n\to\infty$, meaning that $\mathbb P_n\bigl(|\phi_{\rm ZK}(S_n^C)/g_n-1|>\epsilon\bigr)\to0$ for every $\epsilon>0$.
\end{corollary}

\begin{proof}
We use the same four inputs on Brooks--Makover surfaces as in the proof of \cite[Thm.~1.3(3)]{JKSS}, namely we use that 
$\mathbb P_n(g_n\ge n/4+1)\to1$ (in fact $g_n\sim n/2$, cf.\ \cite{Ga}); in particular $g_n\to\infty$ in probability. Moreover, by  \cite[Thm.~2.2(a)]{BM} (H1) holds true with probability 1, meaning that there is $c_0>0$ with $\mathbb P_n\bigl(\lambda_1(S_n^C)\ge c_0\bigr)\to1$. Condition (H2) is also fulfilled with probability 1, by \cite[Thm.~2.2(c)]{BM}. It is left to analyze (BS).

For every $R>0$ and $\nu_*>0$, $\mathbb P_n\bigl(\nu_{S_n^C}(R)>\nu_*\bigr)\to0$.  This is hypothesis (2) of \cite[Lemma 4.8]{JKSS}, verified for Brooks--Makover surfaces in the proof of \cite[Thm.~1.3(3)]{JKSS}. 

Now let $\epsilon,\delta\in(0,1)$. Take $c_0$ for (H1) and $\rho_0=\rho_0(\delta)$ for (H2), and let $C_1=C(c_0,\rho_0)$ be the constant in \eqref{eq. prefinal bound}. Choose $T,R,\nu_*,g_*$ exactly as in the proof of Corollary \ref{cor:phi-random}. Let $n_0$ be so large that probabilities of events $\{g_n\ge g_*\}\, , \{\lambda_1(S_n^C)\ge c_0\},\,  \{\sys(S_n^C)\ge2\rho_0\}\, , \{\nu_{S_n^C}(R)\le\nu_*\}$ are less than $\delta/4$ for all $n\geq n_0$.  Put
\[
\mathcal A_n=\bigl\{g_n\ge g_*,\ \lambda_1(S_n^C)\ge c_0,\ \sys(S_n^C)\ge2\rho_0,\ \nu_{S_n^C}(R)\le\nu_*\bigr\}.
\]
On $\mathcal A_n$, \eqref{eq. prefinal bound} gives $|\phi_{\rm ZK}(S_n^C)/g_n-1|<\epsilon$.  Moreover, $\limsup_n\mathbb P_n(\mathcal A_n^c)\le\delta$.  Since $\delta$ is arbitrary, $\mathbb P_n\bigl(|\phi_{\rm ZK}(S_n^C)/g_n-1|>\epsilon\bigr)\to0$.
\end{proof}

\begin{remark}\label{rem:phi-consequences}
By the identity $\delta_\Fal(X)=-24\,H(X)+2\phi_{\mathrm{ZK}}(X)-8g\log2\pi$ of \cite[Thm.~1.1]{Wil17},
where $H(X)$ is an integral of $\log\|\theta\|$ over $\mathrm{Pic}_{g-1}(X)$, Theorem~\ref{thm:phi} and
\cite[Thm.~1.1]{JKSS} give
\[
\lim_{n\to\infty}\frac{H(X_n)}{g_n}=\frac{2-A-8\log2\pi}{24}
\]
for every sequence as in Theorem~\ref{thm:phi}. Similarly, the invariant
\[
\lambda(X)=\frac{g-1}{6(2g+1)}\,\phi_{\mathrm{ZK}}(X)+\frac1{12}\,\delta_\Fal(X)-\frac g3\log2\pi
\]
of \cite{Zha10} satisfies
\[
\lim_{n\to\infty}\frac{\lambda(X_n)}{g_n}=\frac{1+A}{12}-\frac13\log2\pi .
\]
The limit of $H(X_n)/g_n$ is consistent
with the inequality $H(X)<-\frac g4\log2$, which follows from Jensen's formula, see
\cite[Proof of Cor.~1.2]{Wil17}. Moreover, by the second formula
\[
\phi_{\mathrm{ZK}}(X)=(g+5)\,H(X)-\int_\Theta\log\|\eta\|\,\frac{\nu^{g-1}}{(g-1)!}+2g\log2\pi
\]
of \cite[Thm.~1.3]{Wil17}, where $\Theta\subseteq\mathrm{Pic}_{g-1}(X)$ is the theta divisor and
$\|\eta\|$ is the invariant of \cite{Wil17}, we obtain
\[
\int_\Theta\log\|\eta\|\,\frac{\nu^{g-1}}{(g-1)!}=\frac{2-A-8\log2\pi}{24}\,g_n^2+o\big(g_n^2\big)
\]
for every sequence as in Theorem~\ref{thm:phi}, so that this invariant grows quadratically in the
genus. Previously, the asymptotics of $\phi_{\mathrm{ZK}}$ were known near the boundary of the moduli
space \cite{dJ14,Wil21}, explicit formulas were known in genus two and three, and a uniform lower
bound of order $g$ was obtained in \cite{Wil26}.
\end{remark}

\begin{remark}\label{rem:YYZ}
For every compact Riemann surface $X$ of genus $g\ge2$, the following uniform bounds are known. In their
work on a quantitative uniform Mordell conjecture, the authors of \cite{YYZ26} prove
\[
\phi_{\mathrm{ZK}}(X)\le10^6g^5\max\{\mathrm{sys}(X)^{-1},1\}
\]
and a lower bound of order $g^{-1/3}$, see \cite[Thm.~1.13 and Thm.~9.19]{YYZ26}. The lower bound
was improved in \cite[Thm.~1.1]{Wil26} to
\[
\phi_{\mathrm{ZK}}(X)>\frac{g(g+2)-(2g+1)H_g}{g-1}\ge g-2\log g\qquad(g\ge3).
\]
Both papers use the same normalization $\phi_{\mathrm{ZK}}=-\int g_\mathrm{Ar}\,c_1(\overline{\mathcal
O}(\Delta))^2$ as \eqref{eq:phiZK-def}. Theorem~\ref{thm:phi} shows that the lower bound of
\cite{Wil26} is asymptotically sharp, since $\phi_{\mathrm{ZK}}(X_n)=g_n+o(g_n)$ in every
Benjamini--Schramm convergent family with a uniform spectral gap and a lower bound on the systole.
In this regime the upper bound of \cite{YYZ26} is larger than the true value by a factor of order
$10^6g^4$. For the modular curves, Theorems~\ref{thm:phi-power} and~\ref{thm:phi-power-XN} together
with \cite{Wil26} give the two-sided bounds
\[
-2\log g<\phi_{\mathrm{ZK}}(X_0(N))-g=O\big(g^{1-1/28}\big),\qquad
-2\log g<\phi_{\mathrm{ZK}}(X(N))-g=O\big(g^{1-1/32}\big).
\]
\end{remark}

\section{Power savings for the Zhang--Kawazumi invariant}\label{sec:phi-power}

In this section we show that for the modular curves $X_0(N)$ and $X(N)$, and for congruence towers of
Shimura curves, the asymptotic of Theorem~\ref{thm:phi} holds with a power saving. We use the methods by which power savings for
Faltings's delta function were obtained in \cite[Sect.~7]{JKSS}, namely a quantitative version of the
heat kernel argument, the explicit count of the thin part, and the spectral gap.

\subsection{The modular curves \texorpdfstring{$X_0(N)$}{X0(N)}}\label{sec:phi-X0N}
For these curves the proof of Theorem~\ref{thm:phi} can be made quantitative. We work on
the open curve $Y=Y_0(N)$ with its hyperbolic metric, where the spectral gap
$\lambda_*\ge\frac{975}{4096}$ from \cite{KS2003} is available, see Section~\ref{sec:bg-modular}, rather
than on the compactified curve. Throughout, $N$ is arbitrary, $\mu=\mu_\hyp$, $\vol=\vol(Y)$, $\mathcal G_\hyp$
is the hyperbolic Green's function of $Y$ normalized as in Section~\ref{sec:green}, and
$\rho=\frac{\vol}g\mathcal B-1$ with $\mathcal B$ the Bergman kernel of weight two cusp forms, as in
Section~\ref{sec:bg-hyperbolic}. Since the cusp forms decay exponentially in the cusps and
$\mathcal G_\hyp$ grows only logarithmically there, all integrals below converge.

\begin{lemma}\label{lem:phi-open}
With $|b(x,y)|^2$ defined as in Section~\ref{sec:phi},
\[
\phi_{\mathrm{ZK}}(X_0(N))=\int_{Y\times Y}\mathcal G_\hyp(x,y)\,|b(x,y)|^2\,\mu(x)\,\mu(y)
-\frac g{\vol^2}\int_{Y\times Y}\mathcal G_\hyp(x,y)\,\rho(x)\,\rho(y)\,\mu(x)\,\mu(y).
\]
The second term is $O_\epsilon(N^{-1/4+\epsilon})$.
\end{lemma}

\begin{proof}
The first identity of Lemma~\ref{lem:phi-integral} involves only the complex structure, since
$|b(x,y)|^2\mu(x)\mu(y)$ is the form $|\sum_k\omega_k(x)\bar\omega_k(y)|^2$. Both $\mathcal G_\can$ and
$\mathcal G_\hyp$ are Green's functions of the same operator $\frac1{\pi i}\partial\bar\partial$,
normalized with respect to $\mu_\can$ and $\mu_\shyp$, so that
$\mathcal G_\can(x,y)=\mathcal G_\hyp(x,y)-\phi(x)-\phi(y)$ with
\[
\phi(x)=\int_Y\mathcal G_\hyp(x,\zeta)\,\mu_\can(\zeta)
-\frac12\int_{Y\times Y}\mathcal G_\hyp(\zeta,\eta)\,\mu_\can(\zeta)\,\mu_\can(\eta).
\]
As in the proof of Lemma~\ref{lem:phi-integral}, this gives the identity, where we use that
$\mu_\can=(1+\rho)\,\mu_\shyp$ and that $\int_Y\mathcal G_\hyp(x,y)\,\mu(y)=0$. On the orthogonal
complement of the constants $\mathcal G_\hyp$ acts as $4\pi\Delta_\hyp^{-1}$, so the second term is at most
$\frac{4\pi g}{\lambda_*\vol}\int_Y\rho^2\mu_\shyp$, which is $O_\epsilon(N^{-1/4+\epsilon})$ by the proof of
Proposition~\ref{prop:Chyp}.
\end{proof}

We need a bound for the free-space heat kernel. By \cite{DM88},
\begin{equation}\label{eq:DM-bound}
K_{\mathbb H}(t;r)\le C\,t^{-3/2}(1+r)\,e^{-t/4-r/2-r^2/(4t)}\qquad(t>0,\ r\ge0).
\end{equation}

\begin{lemma}\label{lem:heat-tails}
Let $T\ge1$ and $G_T(r)=4\pi\int_0^TK_{\mathbb H}(t;r)\,dt$. Then
\[
\int_{d(x,y)>2T}G_T(d(x,y))\,\mu(y)\le C\,T^3e^{-T/4},\qquad
\int_{\mathbb H}\big(g_{\mathbb H}-G_T\big)(d(x,y))\,e^{-2d(x,y)}\,\mu(y)\le C\,e^{-T/4}.
\]
\end{lemma}

\begin{proof}
In polar coordinates $\mu=2\pi\sinh r\,dr\,d\theta/(2\pi)\le\pi e^r\,dr$. By \eqref{eq:DM-bound}, the
radial density of $K_{\mathbb H}(t;\cdot)$ is at most $C\,t^{-3/2}(1+r)e^{-(r-t)^2/(4t)}$. For
$t\le T$ and $r\ge2T$ we have $(r-t)^2/(4t)\ge(r-T)^2/(4T)\ge T/4+(r-2T)/4$, which gives the first
bound after integrating over $r\ge2T$ and $t\le T$. For the second, $g_{\mathbb H}-G_T=4\pi\int_T^\infty
K_{\mathbb H}\,dt$, and the radial density of $K_{\mathbb H}(t;\cdot)e^{-2r}$ is at most
$C\,t^{-3/2}(1+r)e^{-t/4-3r/2}$, whose integral over $r$ and $t\ge T$ is $O(e^{-T/4})$.
\end{proof}

\begin{theorem}\label{thm:phi-power}
For every $\epsilon>0$,
\[
\phi_{\mathrm{ZK}}(X_0(N))=g+O_\epsilon\big(g^{1-\theta+\epsilon}\big),\qquad
\theta=\frac{\lambda_*}{2(3+\lambda_*)}\ge\frac{975}{26526}>\frac1{28}.
\]
\end{theorem}

\begin{proof}
We follow the proof of Theorem~\ref{thm:phi} on $Y$, keeping track of the error terms. By
\cite[Prop.~5.4]{JK2009}, $\mathcal B\le C$ on $Y$ uniformly in $N$. Let $M$ be the first term in
Lemma~\ref{lem:phi-open}. Since $\mathcal G_\hyp(x,y)=4\pi\int_0^\infty\big(K_Y(t;x,y)-1/\vol\big)dt$, we
have
\[
M=4\pi\int_0^\infty J(t)\,dt,\qquad
J(t)=\int_{Y\times Y}\Big(K_Y(t;x,y)-\frac1\vol\Big)|b(x,y)|^2\,\mu(x)\,\mu(y).
\]
Although $J(t)$ involves the heat kernel off the diagonal, it is a non-negative combination of the
functions $e^{-\lambda t}$ with $\lambda\ge\lambda_*$. To see this, we first write $|b(x,y)|^2$ as a sum of
products. With $\omega_l=f_l\,dz$ and
\[
F_{lm}(x)=\langle\omega_l,\omega_m\rangle_\hyp(x)=f_l(x)\,\overline{f_m(x)}\,\mathrm{Im}(x)^2,
\]
we have
\[
|b(x,y)|^2=\sum_{l,m=1}^gF_{lm}(x)\,\overline{F_{lm}(y)},\qquad
\sum_{l,m=1}^g|F_{lm}(x)|^2=\mathcal B(x)^2 .
\]
The functions $F_{lm}$ are bounded, since $|F_{lm}|\le\mathcal B\le C$, and they decay exponentially in
the cusps, so they lie in $L^2(Y)$. Next, let $\{\varphi_k\}_{k\ge0}$ be an orthonormal system of
eigenfunctions of $\Delta_\hyp$ on $Y$, with $\varphi_0=\vol^{-1/2}$ and eigenvalues $\lambda_k$, and let
$E_j(x,s)$ be the Eisenstein series at the cusps $P_j$. The spectral expansion of the heat kernel reads
\[
K_Y(t;x,y)-\frac1\vol=\sum_{k\ge1}e^{-\lambda_kt}\varphi_k(x)\varphi_k(y)
+\frac1{4\pi}\sum_j\int_{-\infty}^\infty e^{-(\frac14+r^2)t}E_j(x,\tfrac12+ir)\,
\overline{E_j(y,\tfrac12+ir)}\,dr .
\]
Inserting both expansions into $J(t)$, and noting that the integrals over $x$ and $y$ separate, we
obtain
\[
J(t)=\sum_{l,m=1}^g\Big(\sum_{k\ge1}e^{-\lambda_kt}\big|\langle F_{lm},\varphi_k\rangle\big|^2
+\frac1{4\pi}\sum_j\int_{-\infty}^\infty e^{-(\frac14+r^2)t}\big|\langle F_{lm},E_j(\cdot,\tfrac12+ir)\rangle\big|^2dr\Big).
\]
All coefficients are non-negative, and all exponents satisfy $\lambda_k\ge\lambda_*$ and
$\frac14+r^2\ge\lambda_*$. Hence $J(t)\le e^{-\lambda_*t}J(0)$, where by Parseval's identity, that is,
the spectral decomposition of $L^2(Y)$,
\[
J(0)\le\sum_{l,m=1}^g\|F_{lm}\|^2_{L^2(Y)}=\int_Y\mathcal B^2\,\mu\le C\vol .
\] Therefore $0\le J(t)\le C\vol\,e^{-\lambda_*t}$, and
\[
4\pi\int_T^\infty J(t)\,dt\le\frac{4\pi C}{\lambda_*}\vol\,e^{-\lambda_*T}=O\big(g\,e^{-\lambda_*T}\big).
\]
For $t\le T$ we separate the two terms of $J(t)$. Since $\int_Y|b(x,y)|^2\mu(y)=\mathcal B(x)$ and
$\int_Y\mathcal B\,\mu=g$, the term $1/\vol$ contributes $4\pi Tg/\vol=O(T)$. In the other term we unfold
$K_Y(t;x,y)=\sum_{\gamma\in\Gamma_0(N)}K_{\mathbb H}(t;\tilde x,\gamma\tilde y)$, where $\tilde x$ is a lift of
$x$ and $\tilde b(x,\cdot)$ is the lift of $b(x,\cdot)$ to $\mathbb H$. Altogether,
\[
M=\int_Y\Big(\int_{\mathbb H}G_T(d(\tilde x,y))\,|\tilde b(x,y)|^2\,\mu(y)\Big)\mu(x)+O\big(T+g\,e^{-\lambda_*T}\big),
\qquad G_T(r)=4\pi\int_0^TK_{\mathbb H}(t;r)\,dt .
\]

Put $R=2T$, $s=\tanh(R/2)$, and let $Y_R$ be as in Section~\ref{sec:bg-modular}, so that
$\nu:=\mu_\shyp(Y\setminus Y_R)\le C_\epsilon\big(N^{-1/2+\epsilon}e^{2T}+N^{-1+\epsilon}Te^{(6+4\epsilon)T}\big)$ by
Lemma~\ref{lem:thin-Y}(1). Points $x\notin Y_R$ contribute $O(T\vol\,\nu)$, since the inner integral is at
most $4\pi CT$. For $x\in Y_R$, the part of the inner integral outside $B(\tilde x,R)$ is
$O(T^3e^{-T/4})$ by Lemma~\ref{lem:heat-tails}, and inside the embedded ball the comparison with the
extremal form $\psi_s$ in the proof of Theorem~\ref{thm:phi} gives
\[
\mathcal B(x)\,c(s,T)+O\Big(\Big(1-\frac{\mathcal B(x)}{k_s}\Big)^{1/2}\Big),\qquad
c(s,T)=\int_{D_s}G_T\,|\psi_s|^2_\hyp\,\mu .
\]
By \eqref{eq:ce-limit}, Lemma~\ref{lem:heat-tails} and $|\psi_s|^2_\hyp\mu\le Ce^{-2d}\mu$, together with
$\frac1{\pi s^2}\int_{|w|<s}(-\log|w|^2)\,dA=1-2\log s$, we have $c(s,T)=1+O(e^{-T/4}+e^{-2T})$. By
\eqref{eq:vol-family}, $g/k_s=4\pi s^2g\ge s^2\vol-O_\epsilon(N^{1/2+\epsilon})$, so the Cauchy--Schwarz
argument of Theorem~\ref{thm:phi} bounds the integral of the error term over $Y_R$ by
$O\big(\vol\,(e^{-2T}+\nu+N^{-1/2+\epsilon})^{1/2}\big)$. Finally
$\int_{Y_R}\mathcal B\mu=g+O(\vol\,\nu)$. Altogether,
\[
\frac Mg-1\ll_\epsilon e^{-\lambda_*T}+T^3e^{-T/4}+T\nu+\nu^{1/2}+N^{-1/4+\epsilon}+\frac Tg ,
\]
and $\nu^{1/2}\ll_\epsilon N^{-1/4+\epsilon}e^{T}+N^{-1/2+\epsilon}e^{(3+2\epsilon)T}$. Since
$\lambda_*<\frac14$, we choose $T=\frac{\log N}{2(3+\lambda_*)}$, which balances $e^{-\lambda_*T}$ with
$N^{-1/2}e^{3T}$. Then $N^{-1/4}e^T\le N^{-1/4+1/6}$, and all terms are $O_\epsilon(N^{-\theta+\epsilon})$.
Together with Lemma~\ref{lem:phi-open} and $N/13\le g\le N^{1+\epsilon}$ this gives the claim.
Finally, $\lambda_*\ge975/4096$ and $\lambda\mapsto\lambda/(2(3+\lambda))$ is increasing.
\end{proof}

\begin{remark}\label{rem:phi-power}
The exponent $\theta$ in Theorem~\ref{thm:phi-power} is better than the exponent $\frac1{64}$ for
$\delta_\Fal(X_0(N))$ in \cite{JKSS}, because the argument takes place on the open curve, where the
spectral gap $\frac{975}{4096}$ is available, rather than on the compactified curve. The bottleneck is
the square root in the comparison with the extremal form, which comes from the absence of a pointwise
lower bound for the Bergman kernel. Under the Selberg eigenvalue conjecture, $\theta=\frac1{26}$.
\end{remark}

\subsection{The modular curves \texorpdfstring{$X(N)$}{X(N)}}\label{sec:phi-XN}
The argument of Section~\ref{sec:phi-X0N} applies to the principal congruence subgroups
$\Gamma(N)$, $N\ge3$, and is in fact simpler, since $\Gamma(N)$ has no elliptic elements and its
closed geodesics are long. Let $Y=Y(N)=\Gamma(N)\backslash\mathbb H$, with $p_\Gamma$ cusps, all of width
$N$, and let $X(N)$ be its compactification, of genus $g$. Then
$\vol(Y)=\frac\pi3[\mathrm{PSL}_2(\mathbb Z):\overline{\Gamma(N)}]$, $p_\Gamma=\frac3{\pi N}\vol(Y)$, and
$g\asymp N^3$, see \cite[Ch.~1]{Shi71}. The spectral gap of $Y$ satisfies $\lambda_*\ge\frac{975}{4096}$
\cite{KS2003}, and $\mathcal B\le C$ on $Y$ uniformly in $N$, since the sup-norm bounds of \cite{FJK16} for the
Bergman kernel of weight two cusp forms are uniform for subgroups of finite index in
$\mathrm{PSL}_2(\mathbb Z)$.

\begin{theorem}\label{thm:phi-power-XN}
For every $\epsilon>0$,
\[
\phi_{\mathrm{ZK}}(X(N))=g+O_\epsilon\big(g^{1-\theta'+\epsilon}\big),\qquad
\theta'=\frac{\lambda_*}{6(1+\lambda_*)}\ge\frac{975}{30426}>\frac1{32}.
\]
\end{theorem}

\begin{proof}
We first bound $\int_Y\rho^2\mu_\shyp$ as in the proof of Proposition~\ref{prop:Chyp}. By
Lemma~\ref{lem:bergman-Y}, $q\le(1+a_N)(1+\sinh^{-2}(R/2))$ on $Y_R$, where by the Gauss--Bonnet formula
$a_N=\vol(Y)/(4\pi g)-1=(p_\Gamma-2)/(2g)=O(1/N)$, and $q\le C$ elsewhere. With $R=\frac12\log N$,
Lemma~\ref{lem:thin-Y}(2) gives $\int_Y\rho^2\mu_\shyp=O(N^{-1/2})$. Hence Lemma~\ref{lem:phi-open}
holds for $Y(N)$ with the same proof, the second term being $O(N^{-1/2})$.

We now follow the proof of Theorem~\ref{thm:phi-power}, with $R=2T$ and $T\le\log N-C$, so that
Lemma~\ref{lem:thin-Y}(2) applies and gives $\nu=\mu_\shyp(Y\setminus Y_R)\le Ce^{2T}/N$. Since
$p_\Gamma/\vol(Y)=O(1/N)$, we have $g/k_s\ge s^2\vol(Y)-O(\vol(Y)/N)$. The same argument gives
\[
\frac Mg-1\ll e^{-\lambda_*T}+T^3e^{-T/4}+T\nu+\big(e^{-2T}+\nu+N^{-1}\big)^{1/2}+N^{-1/2}+\frac Tg,
\]
and $\nu^{1/2}\le CN^{-1/2}e^T$. We choose $T=\frac{\log N}{2(1+\lambda_*)}$, which balances
$e^{-\lambda_*T}$ with $N^{-1/2}e^T$. Since $\lambda_*<\frac14$, the term $T^3e^{-T/4}$ is smaller, and
all error terms are $O_\epsilon(N^{-\lambda_*/(2(1+\lambda_*))+\epsilon})$. Since $g\asymp N^3$, this is
$O_\epsilon(g^{-\theta'+\epsilon})$.
\end{proof}

\begin{remark}\label{rem:phi-XN}
The proof for $X(N)$ does not use the count of closed geodesics, because the systole of $Y(N)$ is
about $4\log N$, and the thin part consists of cusp regions only. The exponent $\theta'$ is smaller than
$\theta$ in Theorem~\ref{thm:phi-power} only because $g\asymp N^3$ instead of $g\asymp N$. As a
power of $N$, the error term $N^{-\lambda_*/(2(1+\lambda_*))}$ is better than the one for $X_0(N)$.
\end{remark}

\subsection{Shimura curves}\label{sec:phi-shimura}
For congruence towers of Shimura curves the argument is simpler still, since these curves are compact
and their thin part is empty in the relevant range. Let $X_N$ be the tower of compact Shimura curves
of \cite[Thm.~1.2]{JKSS}, attached to the principal congruence subgroups of level $N$ of the group of
norm one units of a maximal order in an indefinite quaternion algebra over $\mathbb Q$, and let $g$ be
the genus of $X_N$. By \cite[Thm.~1.2]{JKSS} and its proof,
\[
\lambda_1(X_N)\ge\frac{975}{4096},\qquad \mathrm{sys}(X_N)\ge4\log N-2\log\tfrac32,\qquad g\asymp N^3,
\]
the first bound coming from \cite{KS2003} via the Jacquet--Langlands correspondence.

\begin{theorem}\label{thm:phi-power-shimura}
For every $\epsilon>0$,
\[
\phi_{\mathrm{ZK}}(X_N)=g+O_\epsilon\big(g^{1-\theta''+\epsilon}\big),\qquad
\theta''=\frac13\min\Big\{\lambda_1,\frac14\Big\}\ge\frac{325}{4096}>\frac1{13},
\]
where $\lambda_1=\lambda_1(X_N)$.
\end{theorem}

\begin{proof}
We follow the proof of Theorem~\ref{thm:phi-power} on the compact surface $X=X_N$, where there is no
continuous spectrum and $\vol(X)=4\pi(g-1)$. Every point of $X$ has injectivity radius at least
$\frac12\mathrm{sys}(X)$. We take $R\le\frac12\mathrm{sys}(X)$, so that $X_R=X$, that is, the thin part
is empty. By
Lemma~\ref{lem:phi-integral}, $\phi_{\mathrm{ZK}}(X)=M-C_\hyp/(4g)$, with $M$ as in the proof of
Theorem~\ref{thm:phi-power}. Since $X_R=X$, Lemma~\ref{lem:bergman-Y} gives
$q\le(1-\frac1g)\coth^2(R/2)$ everywhere, so that
\[
\int_X\rho^2\,\mu_\shyp=\int_Xq^2\,\mu_\shyp-1\le\sup_Xq-1\le\frac1{\sinh^2(R/2)},
\]
and therefore $C_\hyp/(4g)=O(e^{-R})$, as in the proof of Proposition~\ref{prop:Chyp}. For $M$, the
argument of Theorem~\ref{thm:phi-power} applies with $\nu=0$ and without the term $N^{-1/2+\epsilon}$,
since $g/k_s=4\pi s^2g\ge s^2\vol(X)$. With $R=2T$ it gives
\[
\frac Mg-1\ll e^{-\lambda_1T}+T^3e^{-T/4}+e^{-T}+\frac Tg .
\]
We choose $T=\frac14\mathrm{sys}(X)\ge\log N-\frac12\log\frac32$, so that $R=2T=\frac12\mathrm{sys}(X)$.
Then all terms are $O_\epsilon(N^{-\min\{\lambda_1,1/4\}+\epsilon})$, and since $g\asymp N^3$, this is
$O_\epsilon(g^{-\theta''+\epsilon})$. Finally $\min\{\lambda_1,\frac14\}\ge\frac{975}{4096}$, so that
$\theta''\ge\frac{975}{12288}=\frac{325}{4096}$.
\end{proof}

Together with \cite[Thm.~1.1]{Wil26}, Theorem~\ref{thm:phi-power-shimura} gives
\[
-2\log g<\phi_{\mathrm{ZK}}(X_N)-g=O\big(g^{1-1/13}\big).
\]
The exponent is better than for $X_0(N)$ and $X(N)$, because the thin part of $X_N$ is empty in the
relevant range, so that the comparison with the extremal form costs only $e^{-R/2}$.

\section{The Gross--Schoen cycle and effective Bogomolov bounds}\label{sec:GS}

In this section $N$ is squarefree with $(N,6)=1$, and $X=X_0(N)$ over $\mathbb Q$ with its minimal
regular model $\mathcal X_0(N)$, which is semistable. Let $\xi\in\mathrm{Pic}^1(X)\otimes\mathbb Q$ be
the class with $(2g-2)\xi=K_X$, and let $\Delta_\xi$ be the canonical Gross--Schoen cycle in
$\mathrm{CH}^2(X^3)_{\mathbb Q}$ \cite{GS95,Zha10}. By \cite[Thm.~1.3.1]{Zha10},
\begin{equation}\label{eq:zhang-GS}
\langle\Delta_\xi,\Delta_\xi\rangle=\frac{2g+1}{2g-2}\,\overline\omega_a^2-\phi_{\mathrm{ZK}}(X(\mathbb C))
-\sum_{p\mid N}\phi(\Gamma_p)\log p,
\end{equation}
where $\Gamma_p$ is the polarized metrized reduction graph of $\mathcal X_0(N)$ at $p$, and
$\overline\omega_a^2$ is the admissible self-intersection of the relative dualizing sheaf. By
\cite[Thm.~5.5]{Zha93},
\begin{equation}\label{eq:zhang-adm}
\overline\omega_a^2=\overline\omega^2_{\mathcal X_0(N)}-\sum_{p\mid N}\varepsilon(\Gamma_p)\log p .
\end{equation}
The height $\langle\Delta_\xi,\Delta_\xi\rangle$ is conjectured to be non-negative
\cite[Conj.~1.4.1]{Zha10}, as a consequence of the arithmetic standard conjectures.

\subsection{The graph invariants}
Let $\Gamma$ be a polarized metrized graph of genus $g$, with genus function $q$ on the vertices and
canonical divisor $K=\sum_x(v(x)-2+2q(x))\,x$, where $v(x)$ is the valence. Let $r(x,y)$ be the
effective resistance, $\ell(\Gamma)$ the total length,
\[
\tau(\Gamma)=\frac14\int_\Gamma\Big(\frac{\partial}{\partial x}r(x,y)\Big)^2dx,\qquad
\theta(\Gamma)=\sum_{x,y}(v(x)-2+2q(x))(v(y)-2+2q(y))\,r(x,y),
\]
where $\tau(\Gamma)$ does not depend on $y$ \cite{BR07}. Then
\begin{equation}\label{eq:graph-invariants}
\phi(\Gamma)=\frac{5g-2}g\,\tau(\Gamma)+\frac{\theta(\Gamma)}{4g}-\frac{\ell(\Gamma)}4,\qquad
\varepsilon(\Gamma)=\frac{\theta(\Gamma)}{2g}+\frac{4(g-1)}g\,\tau(\Gamma).
\end{equation}
The first formula is \cite[Prop.~2.9]{Cin11}. The second follows from the definition
\[
\varepsilon(\Gamma)=\int\!\!\int r(x,y)\,\delta_K(x)\,\mu_{\mathrm{ad}}(y)
\]
of \cite{Zha93}, the
expression $\mu_{\mathrm{ad}}=\frac1{2g}(\delta_K+2\mu_{\mathrm{can}})$ of \cite[Thm.~3.2]{Zha93}, and the
identity $\int_\Gamma r(x,y)\,\mu_{\mathrm{can}}(y)=2\tau(\Gamma)$ of \cite{BR07}. As a check, for a
single loop of length $L$ at a vertex of genus $g-1$, \eqref{eq:graph-invariants} gives
$\varepsilon=\frac{(g-1)L}{3g}$ and $\phi=\frac{(g-1)L}{6g}$, the known values for a non-separating
node, see \cite[(1.6)]{Cin11}.

\begin{lemma}\label{lem:reduction-graph}
Let $p\mid N$ and $M=N/p$. The polarized metrized graph $\Gamma_p$ of $\mathcal X_0(N)$ at $p$ is a
dipole graph. It has two vertices, each of genus $g(X_0(M))$, joined by $n_1=S'_p$ edges of length $1$,
$n_2=\xi_p(-1)\,\varepsilon_2(M)$ edges of length $2$, and $n_3=\xi_p(-3)\,\varepsilon_3(M)$ edges of
length $3$, where $\xi_p(m)=\frac12\big(1-(\frac mp)\big)$ and $S'_p$ is given by \eqref{eq:Sp}.
\end{lemma}

\begin{proof}
By the description of the special fibre in \cite[\S4.2]{AU97}, see also \cite[Sect.~3]{DM}, it
consists of two copies of $X_0(M)\otimes\mathbb F_p$ meeting transversally in $S'_p$ points, of
$n_2$ rational curves meeting each copy once, and of $n_3$ chains of two rational curves joining
the two copies. All nodes have thickness one, since the model is regular. In the metrized graph,
rational components of valence two are points on edges, so the $n_2$ curves give edges of
length $2$ and the $n_3$ chains give edges of length $3$.
\end{proof}

The genus of this graph is $2g(X_0(M))+n_1+n_2+n_3-1$, which equals $g$, as it must, since the
arithmetic genus of the special fibre of $\mathcal X_0(N)$ equals the genus of $X_0(N)$.

\begin{lemma}\label{lem:banana}
Let $\Gamma$ be the dipole graph with two vertices of genus $q$ joined by $n\ge2$ edges of lengths
$\ell_1,\dots,\ell_n$. Put $S=\sum_i\ell_i^{-1}$, $R_i=(S-\ell_i^{-1})^{-1}$, $L_i=\ell_i+R_i$ and
$k=n-2+2q$. Then
\[
\theta(\Gamma)=\frac{2k^2}S,\qquad
\tau(\Gamma)=\frac1{24}\sum_{i=1}^n\frac{L_i^3-(L_i-2\ell_i)^3}{L_i^2},\qquad \ell(\Gamma)=\sum_i\ell_i .
\]
\end{lemma}

\begin{proof}
Denote the two vertices by $A$ and $B$. Both have valence $n$ and genus $q$, so their coefficient in
the canonical divisor is $n-2+2q=k$. All other points of $\Gamma$ lie in the interior of an edge,
where the valence is $2$ and the genus is $0$, so their coefficient vanishes. Hence $K=k(A+B)$, and
the sum defining $\theta(\Gamma)$ has the two non-zero terms $(x,y)=(A,B)$ and $(B,A)$, since
$r(A,A)=r(B,B)=0$. The edges between $A$ and $B$ are resistors in parallel, so that $r(A,B)=1/S$, and
$\theta(\Gamma)=2k^2/S$.

Since $\tau(\Gamma)$ does not depend on the choice of $y$ \cite{BR07}, we may take $y=A$. Let $x$ be the
point of the $i$-th edge at distance $u\in[0,\ell_i]$ from $A$. There are two paths from $A$ to $x$,
namely along the $i$-th edge, of resistance $u$, and through $B$, of resistance $R_i+(\ell_i-u)$, where
$R_i=(S-\ell_i^{-1})^{-1}$ is the resistance between $A$ and $B$ through the other $n-1$ edges. These
two paths are in parallel, so that
\[
r(A,x)=\frac{u\,(L_i-u)}{u+(L_i-u)}=\frac{u\,(L_i-u)}{L_i},\qquad
\frac{\partial}{\partial u}r(A,x)=\frac{L_i-2u}{L_i}.
\]
Summing over the edges,
\[
\tau(\Gamma)=\frac14\sum_{i=1}^n\int_0^{\ell_i}\frac{(L_i-2u)^2}{L_i^2}\,du
=\frac1{24}\sum_{i=1}^n\frac{L_i^3-(L_i-2\ell_i)^3}{L_i^2}.
\]
Finally, the total length is $\ell(\Gamma)=\sum_i\ell_i$, and the genus of $\Gamma$ is
$b_1(\Gamma)+2q=n-1+2q$.
\end{proof}

\begin{proposition}\label{prop:graph-asymptotics}
For every $p\mid N$,
\[
\phi(\Gamma_p)=\frac g6\cdot\frac{p-1}{p+1}+O\big(2^{\omega(N)}\big),\qquad
\varepsilon(\Gamma_p)=\frac g3\cdot\frac{p-1}{p+1}+O\big(2^{\omega(N)}\big),
\]
with absolute implied constants.
\end{proposition}

\begin{proof}
By \eqref{eq:Sp} and \eqref{eq:genus-family}, $n_1=S'_p=g\frac{p-1}{p+1}+O(2^{\omega(N)})\ge\frac g4$
for $N$ large, and $n_2+n_3=O(2^{\omega(N)})$. For an edge of length $1$ we have $R_i\le1/(n_1-1)$,
and $\frac{L^3-(L-2)^3}{L^2}=6-\frac{12}L+\frac8{L^2}=2+O(R_i)$ for $L=1+R_i$. Each edge of length
$2$ or $3$ contributes $O(1)$. Hence $\tau(\Gamma_p)=\frac{n_1}{12}+O(2^{\omega(N)})$. Moreover
$k\le g$ and $S\ge n_1$, so $\theta(\Gamma_p)/g\le2g/n_1=O(1)$, and
$\ell(\Gamma_p)=n_1+O(2^{\omega(N)})$. Inserting this into \eqref{eq:graph-invariants},
\[
\phi(\Gamma_p)=\frac{5n_1}{12}-\frac{n_1}4+O\big(2^{\omega(N)}\big)=\frac{n_1}6+O\big(2^{\omega(N)}\big),
\qquad
\varepsilon(\Gamma_p)=\frac{n_1}3+O\big(2^{\omega(N)}\big).
\qedhere
\]
\end{proof}

\subsection{The height of the Gross--Schoen cycle}

\begin{theorem}\label{thm:GS}
Let $N$ be squarefree with $(N,6)=1$. Then
\[
\langle\Delta_\xi,\Delta_\xi\rangle=\frac52\,g\log N-g\sum_{p\mid N}\frac{\log p}{p+1}
+\big(48\zeta_{\mathbb Q}'(-1)-3\big)\,g+O\big(g^{1-1/28}\big).
\]
In particular $\langle\Delta_\xi,\Delta_\xi\rangle>0$ for all sufficiently large $N$.
\end{theorem}

\begin{proof}
Put $\Sigma'=\sum_{p\mid N}\log p/(p+1)$, and note that $\sum_{p\mid N}\frac{p-1}{p+1}\log p=\log N-2\Sigma'$
and $2^{\omega(N)}\log N=O_\epsilon(N^\epsilon)$. By Theorem~\ref{thm:main-omega},
\eqref{eq:zhang-adm} and Proposition~\ref{prop:graph-asymptotics},
\begin{equation}\label{eq:omega-a}
\overline\omega_a^2=\frac83\,g\log N-\frac43\,g\,\Sigma'+\big(48\zeta_{\mathbb Q}'(-1)-2\big)\,g
+O_\epsilon\big(g^{3/4+\epsilon}\big).
\end{equation}
Since $\frac{2g+1}{2g-2}=1+O(1/g)$, the factor in \eqref{eq:zhang-GS} changes
$\overline\omega_a^2$ only by $O(\log N)$. By Proposition~\ref{prop:graph-asymptotics},
$\sum_p\phi(\Gamma_p)\log p=\frac g6\log N-\frac g3\Sigma'+O_\epsilon(N^\epsilon)$, and by
Theorem~\ref{thm:phi-power}, $\phi_{\mathrm{ZK}}(X(\mathbb C))=g+O(g^{1-1/28})$. Inserting this into
\eqref{eq:zhang-GS} gives the claim, since $\frac83-\frac16=\frac52$ and $-\frac43+\frac13=-1$, and
since all other error terms are $O_\epsilon(g^{3/4+\epsilon})$.
\end{proof}

\begin{remark}
The leading term $\frac52g\log N$ only requires the leading asymptotic of
$\overline\omega^2_{\mathcal X_0(N)}$, Proposition~\ref{prop:graph-asymptotics} and the crude bound
$\phi_{\mathrm{ZK}}(X(\mathbb C))=O(g)$. The second-order terms with error $o(g)$ require
Theorems~\ref{thm:main-omega} and~\ref{thm:phi}, and the power saving requires
Theorem~\ref{thm:phi-power}. The archimedean invariant
$\phi_{\mathrm{ZK}}$ contributes only to the constant $48\zeta_{\mathbb Q}'(-1)-3$.
\end{remark}

\subsection{Effective Bogomolov bounds}
The Bogomolov conjecture for curves of genus $g\ge2$ over number fields asserts that the essential
minimum of the Néron--Tate height on the image of the curve in its Jacobian is positive. By
\cite{Zha93}, it is equivalent to the positivity of the admissible self-intersection. The conjecture
was proved in \cite{Ull98}, and generalized to subvarieties of abelian varieties in \cite{Zha98}. Uniform versions, with a lower
bound depending only on the genus, were obtained in \cite{DGH21,Kuh21}, and explicit uniform bounds in
\cite{Wil26,YYZ26}. In this subsection we make the bounds explicit for the curves $X_0(N)$.

Let $C$ be a curve of genus $g\ge2$ over a number field $K$, and let $\xi$ be as above, defined over
$K$ after a finite extension. Let $\hat h$ be the Néron--Tate height on the Jacobian associated with
the symmetric theta divisor defined by the Abel--Jacobi map $x\mapsto x-\xi$, as in
\cite[\S2.1]{YYZ26}, and let
\[
e'(C)=\sup_{Z}\ \inf_{x\in C(\overline{\mathbb Q})\setminus Z}\hat h(x-\xi)
\]
be the essential minimum, where $Z$ runs over the finite subsets of $C(\overline{\mathbb Q})$. We write
$\overline\omega_a^2$ for the admissible self-intersection of $C/K$, so that
$\overline\omega_a^2/[K:\mathbb Q]$ does not depend on $K$.

\begin{lemma}\label{lem:successive-minima}
With this normalization,
\[
\frac{\overline\omega_a^2}{8(g-1)[K:\mathbb Q]}\le e'(C)\le\frac{\overline\omega_a^2}{4(g-1)[K:\mathbb Q]}.
\]
\end{lemma}

\begin{proof}
We use the height $h_{\overline\omega_a}$ on $C(\overline{\mathbb Q})$ with respect to the admissible
canonical bundle $\overline\omega_a$ of \cite{Zha93}, normalized so that for a point $x$ defined over $K$
it is the arithmetic degree of $\overline\omega_a$ restricted to the section given by $x$. By
\cite[Thm.~2.7(1)]{YYZ26}, which follows from the arithmetic Hodge index theorem and the adjunction
formula,
\begin{equation}\label{eq:height-points}
h_{\overline\omega_a}(x)=\frac{2g-2}g\,[K:\mathbb Q]\,\hat h(x-\xi)+c,\qquad
c=\frac{\overline\omega_a^2}{4g(g-1)}.
\end{equation}
The successive minima of $h_{\overline\omega_a}$ on the curve $C$ are
\[
e_1=\sup_Z\ \inf_{x\in C(\overline{\mathbb Q})\setminus Z}h_{\overline\omega_a}(x),\qquad
e_2=\inf_{x\in C(\overline{\mathbb Q})}h_{\overline\omega_a}(x),
\]
where $Z$ runs over the finite subsets of $C(\overline{\mathbb Q})$, so that $e_1\ge e_2$. Since
\eqref{eq:height-points} is an increasing affine function of $\hat h(x-\xi)$, the essential minimum $e_1$
corresponds to $e'(C)$, namely
\[
e_1=\frac{2g-2}g\,[K:\mathbb Q]\,e'(C)+c .
\]
Moreover $e_2\ge c$, since $\hat h\ge0$. The theorem of successive minima \cite[Thm.~5.2]{Zha95},
applied to the nef and big adelic line bundle $\overline\omega_a$ on the curve $C$, states that
\[
e_1\ge\frac{\overline\omega_a^2}{2\deg\omega}\ge\frac{e_1+e_2}2,\qquad \deg\omega=2g-2,
\]
where the middle term is the normalized height of $C$ with respect to $\overline\omega_a$. The first
inequality gives
\[
\frac{2g-2}g\,[K:\mathbb Q]\,e'(C)\ge\frac{\overline\omega_a^2}{4(g-1)}-c=\frac{\overline\omega_a^2}{4g},
\]
which is the lower bound. The second inequality gives
$e_1\le\frac{\overline\omega_a^2}{2(g-1)}-e_2\le\frac{\overline\omega_a^2}{2(g-1)}-c$, hence
\[
\frac{2g-2}g\,[K:\mathbb Q]\,e'(C)\le\frac{\overline\omega_a^2}{2(g-1)}-2c=\frac{\overline\omega_a^2}{2g},
\]
which is the upper bound.
\end{proof}

In the normalization of \cite{Zha93}, where the Néron--Tate height is taken with respect to twice the
theta divisor, both bounds are multiplied by $2$. For the curves $X_0(N)$ we have $K=\mathbb Q$, and
\eqref{eq:omega-a} gives the following two-sided bound.

\begin{corollary}[Corollary~\ref{cor:main-bogomolov}]\label{cor:bogomolov}
Let $N$ be squarefree with $(N,6)=1$, and put $\Sigma'=\sum_{p\mid N}\frac{\log p}{p+1}$. Then
\[
\frac13\log N-\frac16\,\Sigma'+6\zeta_{\mathbb Q}'(-1)-\frac14+o(1)\le e'(X_0(N))
\le\frac23\log N-\frac13\,\Sigma'+12\zeta_{\mathbb Q}'(-1)-\frac12+o(1).
\]
\end{corollary}

\begin{proof}
Insert \eqref{eq:omega-a} into Lemma~\ref{lem:successive-minima}.
\end{proof}

Corollary~\ref{cor:bogomolov} refines the leading-order bound obtained from
\eqref{eq:omega-leading} in \cite{MU98}. It determines $e'(X_0(N))$ up to a factor of $2$, with
explicit terms of second order. It does not depend on Theorem~\ref{thm:phi}.

For curves whose second-order self-intersection is not known, one can use the inequality
\begin{equation}\label{eq:omega-a-phi}
\overline\omega_a^2\ge\frac{g-1}{2g+1}\,\phi(C),\qquad
\phi(C)=\sum_v\epsilon_v\,\phi(C_v)\ge\sum_{v\mid\infty}\epsilon_v\,\phi_{\mathrm{ZK}}(C_v),
\end{equation}
which is \cite[Thm.~1.2]{Wil22}, see also \cite[Thm.~2.4]{YYZ26},
where $\epsilon_v=2$ for complex places and $\epsilon_v=1$ otherwise, and where we used that the local
invariants $\phi(C_v)$ at the finite places are non-negative \cite{Cin11}.

\begin{remark}\label{rem:uniform-bogomolov}
Inserting the lower bound of \cite[Thm.~1.1]{Wil26} into \eqref{eq:omega-a-phi} and
Lemma~\ref{lem:successive-minima} gives
\[
e'(C)\ge\frac1{8(g-1)}\Big(\frac{g(g+2)}{2g+1}-H_g\Big)=\frac1{16}+O\Big(\frac{\log g}g\Big)
\]
for every curve $C$ of genus $g\ge2$ over a number field, which is \cite[Cor.~1.3]{Wil26} in our
normalization. This uniform bound uses only the archimedean places. For the curves $X_0(N)$ our results
give asymptotically much better bounds, which tend to infinity with $N$. Let $N$ be squarefree with
$(N,6)=1$, and put $\Sigma'=\sum_{p\mid N}\frac{\log p}{p+1}$.
\begin{enumerate}
\item Inserting the finite-place invariants of Proposition~\ref{prop:graph-asymptotics} and
Theorem~\ref{thm:phi} into \eqref{eq:omega-a-phi} gives
$\phi(X_0(N))=g+\frac g6\big(\log N-2\Sigma'\big)+o(g)$, and hence
\[
e'(X_0(N))\ge\frac1{16}+\frac1{96}\big(\log N-2\Sigma'\big)+o(1).
\]
\item The full admissible self-intersection, Corollary~\ref{cor:bogomolov}, gives the stronger bound
\[
e'(X_0(N))\ge\frac13\log N-\frac16\,\Sigma'+6\zeta_{\mathbb Q}'(-1)-\frac14+o(1),
\]
whose leading coefficient is $32$ times larger, together with the upper bound of the same order.
\end{enumerate}
On the other hand, if the Riemann surfaces $C_\sigma(\mathbb C)$ satisfy the hypotheses of
Theorem~\ref{thm:phi}, uniformly in $\sigma$, then $\sum_{v\mid\infty}\epsilon_v\,\phi_{\mathrm{ZK}}(C_v)
=[K:\mathbb Q]\,(g+o(g))$. For such curves, the archimedean contribution to \eqref{eq:omega-a-phi}
alone cannot give a constant better than $\frac1{16}$, and any improvement has to come from the
finite places, as in (1) and (2).
\end{remark}

\subsection*{Acknowledgments}
We thank Peter Sarnak for raising the question of the behaviour of Arakelov invariants of
hyperbolic Riemann surfaces in large genus, which motivated this work and its companion
\cite{JKSS}. We refer in particular to his addendum on an archimedean McKay law to the lecture
\cite{Sar25}.


\begin{thebibliography}{99}

\bibitem{AU97} A.~Abbes and E.~Ullmo, \emph{Auto-intersection du dualisant relatif des courbes
modulaires $X_0(N)$}, J.\ Reine Angew.\ Math.\ \textbf{484} (1997), 1--70.

\bibitem{AryAbh} A.~Aryasomayajula, \emph{Bounds for canonical Green's function at cusps}, Abh.\
Math.\ Semin.\ Univ.\ Hambg.\ \textbf{84} (2014), 233--256.

\bibitem{Ary14} A.~Aryasomayajula, \emph{Bounds for Green's functions on noncompact hyperbolic
Riemann orbisurfaces of finite volume}, Math.\ Z.\ \textbf{280} (2015), 85--133.

\bibitem{BR07} M.~Baker and R.~Rumely, \emph{Harmonic analysis on metrized graphs}, Canad.\ J.\ Math.\
\textbf{59} (2007), 225--275.

\bibitem{BBC} D.~Banerjee, D.~Borah, and C.~Chaudhuri, \emph{Arakelov self-intersection numbers of
minimal regular models of modular curves $X_0(p^2)$}, Math.\ Z.\ \textbf{296} (2020), 1287--1329.

\bibitem{BM} R.~Brooks and E.~Makover, \emph{Random construction of Riemann surfaces}, J.\ Differential Geom.\ 68 (2004), 121--157.

\bibitem{Cin11} Z.~Cinkir, \emph{Zhang's conjecture and the effective Bogomolov conjecture over
function fields}, Invent.\ Math.\ \textbf{183} (2011), 517--562.

\bibitem{DM88} E.~B.~Davies and N.~Mandouvalos, \emph{Heat kernel bounds on hyperbolic space and
Kleinian groups}, Proc.\ London Math.\ Soc.\ (3) \textbf{57} (1988), 182--208.

\bibitem{DI82} J.-M.~Deshouillers and H.~Iwaniec, \emph{Kloosterman sums and Fourier coefficients of
cusp forms}, Invent.\ Math.\ \textbf{70} (1982), 219--288.

\bibitem{DGP18} E.~D'Hoker, M.~B.~Green, and B.~Pioline, \emph{Higher genus modular graph functions,
string invariants, and their exact asymptotics}, Comm.\ Math.\ Phys.\ \textbf{366} (2019), 927--979.

\bibitem{DGH21} V.~Dimitrov, Z.~Gao, and P.~Habegger, \emph{Uniformity in Mordell--Lang for curves},
Ann.\ of Math.\ (2) \textbf{194} (2021), 237--298.

\bibitem{DM} P.~Dolce and P.~Mercuri, \emph{Intersection matrices for the minimal regular model of
$X_0(N)$ and applications to the Arakelov canonical sheaf}, J.\ London Math.\ Soc.\ (2) \textbf{110}
(2024), e12964.

\bibitem{Edi90} B.~Edixhoven, \emph{Minimal resolution and stable reduction of $X_0(N)$}, Ann.\
Inst.\ Fourier \textbf{40} (1990), 31--67.

\bibitem{Fal84} G.~Faltings, \emph{Calculus on arithmetic surfaces}, Ann.\ of Math.\ (2)
\textbf{119} (1984), 387--424.

\bibitem{FJK16} J.~S.~Friedman, J.~Jorgenson, and J.~Kramer, \emph{Uniform sup-norm bounds on average for
cusp forms of higher weights}, in: Arbeitstagung Bonn 2013, Progr.\ Math.\ \textbf{319},
Birkh\"auser/Springer, Cham, 2016, 127--154.

\bibitem{Ga} A.~Gamburd, \emph{Poisson--Dirichlet distribution for random Belyi surfaces}, Ann.\ Probab.\ 34 (2006), 1827--1848.

\bibitem{GZ24} Z.~Gao and S.-W.~Zhang, \emph{Heights and periods of algebraic cycles in families},
preprint (2024).

\bibitem{Gol73} L.~J.~Goldstein, \emph{Dedekind sums for a Fuchsian group.~I}, Nagoya Math.\ J.\
\textbf{50} (1973), 21--47.

\bibitem{GvP} M.~Grados and A.-M.~von Pippich, \emph{Self-intersection of the relative dualizing
sheaf on modular curves $X(N)$}, preprint, arXiv:2205.11437 (2022).

\bibitem{GS95} B.~H.~Gross and C.~Schoen, \emph{The modified diagonal cycle on the triple product of
a pointed curve}, Ann.\ Inst.\ Fourier \textbf{45} (1995), 649--679.

\bibitem{GZ86} B.~H.~Gross and D.~B.~Zagier, \emph{Heegner points and derivatives of $L$-series},
Invent.\ Math.\ \textbf{84} (1986), 225--320.

\bibitem{Hej83} D.~A.~Hejhal, \emph{The Selberg trace formula for $\mathrm{PSL}(2,\mathbb R)$. Vol.~2},
Lecture Notes in Math.\ \textbf{1001}, Springer-Verlag, Berlin, 1983.

\bibitem{Hux84} M.~N.~Huxley, \emph{Scattering matrices for congruence subgroups}, in: Modular Forms
(Durham, 1983), Ellis Horwood, Chichester, 1984, 141--156.

\bibitem{Hux90} M.~N.~Huxley, \emph{Conjugacy classes in congruence subgroups}, in: Proceedings of
the Conference on Automorphic Forms and Analytic Number Theory (R.~Murty, ed.), Publications CRM,
Universit\'e de Montr\'eal, 1990, 65--88.

\bibitem{dJ14} R.~de Jong, \emph{Asymptotic behavior of the Kawazumi--Zhang invariant for
degenerating Riemann surfaces}, Asian J.\ Math.\ \textbf{18} (2014), 507--524.

\bibitem{dJ16} R.~de Jong, \emph{Torus bundles and $2$-forms on the universal family of Riemann surfaces},
in: Handbook of Teichm\"uller Theory, Vol.~VI, IRMA Lect.\ Math.\ Theor.\ Phys.\ \textbf{27}, Eur.\
Math.\ Soc., Z\"urich, 2016, 195--227.

\bibitem{JK01} J.~Jorgenson and J.~Kramer, \emph{Bounds for special values of Selberg zeta
functions of Riemann surfaces}, J.\ Reine Angew.\ Math.\ \textbf{541} (2001), 1--28.

\bibitem{JK06a} J.~Jorgenson and J.~Kramer, \emph{Expressing Arakelov invariants using hyperbolic heat
kernels}, in: The Ubiquitous Heat Kernel, Contemp.\ Math.\ \textbf{398}, Amer.\ Math.\ Soc.,
Providence, RI, 2006, 295--309.

\bibitem{JK06} J.~Jorgenson and J.~Kramer, \emph{Bounds on canonical Green's functions},
Compositio Math.\ \textbf{142} (2006), 679--700.

\bibitem{JK2009} J.~Jorgenson and J.~Kramer, \emph{Bounds on Faltings's delta function
through covers}, Ann.\ of Math.\ (2) \textbf{170} (2009), 1--43.

\bibitem{JK-ALM} J.~Jorgenson and J.~Kramer, \emph{Sup-norm bounds for automorphic forms and
Eisenstein series}, in: Arithmetic Geometry and Automorphic Forms, Adv.\ Lect.\ Math.\ \textbf{19},
Higher Education Press and International Press, 2011, 407--444.

\bibitem{JKSS} J.~Jorgenson, J.~Kramer, L.~Smajlovi\'c, and P.~Spilioti, \emph{Deterministic and
probabilistic asymptotics for Faltings's delta function}, preprint (2026).

\bibitem{Kaw08} N.~Kawazumi, \emph{Johnson's homomorphisms and the Arakelov--Green function},
preprint, arXiv:0801.4218 (2008).

\bibitem{KS2003} H.~H.~Kim, \emph{Functoriality for the exterior square of $\mathrm{GL}_4$ and the
symmetric fourth of $\mathrm{GL}_2$}, with Appendix~1 by D.~Ramakrishnan and Appendix~2 by
H.~H.~Kim and P.~Sarnak, J.\ Amer.\ Math.\ Soc.\ \textbf{16} (2003), 139--183.

\bibitem{Kuh21} L.~K\"uhne, \emph{Equidistribution in families of abelian varieties and uniformity},
preprint, arXiv:2101.10272 (2021).

\bibitem{Maj} P.~Majumder, \emph{Bounds for canonical Green's functions of cofinite Fuchsian groups
at cusps}, PhD thesis, TU Darmstadt, 2021.

\bibitem{MvP} P.~Majumder and A.-M.~von Pippich, \emph{Bounds for canonical Green's functions at
cusps}, Res.\ Number Theory \textbf{11} (2025), doi:10.1007/s40993-025-00663-5.

\bibitem{Mayer} H.~Mayer, \emph{Self-intersection of the relative dualizing sheaf on modular curves
$X_1(N)$}, J.\ Th\'eor.\ Nombres Bordeaux \textbf{26} (2014), 111--161.

\bibitem{MU98} P.~Michel and E.~Ullmo, \emph{Points de petite hauteur sur les courbes modulaires
$X_0(N)$}, Invent.\ Math.\ \textbf{131} (1998), 645--674.

\bibitem{MB89} L.~Moret-Bailly, \emph{La formule de Noether pour les surfaces arithm\'etiques},
Invent.\ Math.\ \textbf{98} (1989), 491--498.

\bibitem{Na} F.~Naud, \emph{Determinants of Laplacians on random hyperbolic surfaces}, J.\ Anal.\ Math.\ 151 (2023), 265--291.

\bibitem{Pe} B.~Petri, \emph{Random regular graphs and the systole of a random surface}, J.\ Topol.\ 10 (2017), 211--267.

\bibitem{Sar25} P.~Sarnak, \emph{Spectra of surfaces and graphs}, lecture at Pennsylvania State
University, October 16, 2025, with an addendum on an archimedean McKay law, available at
\url{https://publications.ias.edu/sarnak/works}.

\bibitem{Shi71} G.~Shimura, \emph{Introduction to the Arithmetic Theory of Automorphic
Functions}, Publ.\ Math.\ Soc.\ Japan \textbf{11}, Iwanami Shoten and Princeton Univ.\ Press, 1971.

\bibitem{Ull98} E.~Ullmo, \emph{Positivit\'e et discr\'etion des points alg\'ebriques des courbes}, Ann.\ of
Math.\ (2) \textbf{147} (1998), 167--179.

\bibitem{Ull00} E.~Ullmo, \emph{Hauteur de Faltings de quotients de $J_0(N)$, discriminants
d'alg\`ebres de Hecke et congruences entre formes modulaires}, Amer.\ J.\ Math.\ \textbf{122}
(2000), 83--115.

\bibitem{Wil17} R.~Wilms, \emph{New explicit formulas for Faltings' delta-invariant}, Invent.\ Math.\
\textbf{209} (2017), 481--539.

\bibitem{Wil21} R.~Wilms, \emph{Degeneration of Riemann theta functions and of the Zhang--Kawazumi
invariant with applications to a uniform Bogomolov conjecture}, preprint, arXiv:2101.04024 (2021).

\bibitem{Wil22} R.~Wilms, \emph{On arithmetic intersection numbers on self-products of curves}, J.\
Algebraic Geom.\ \textbf{31} (2022), 397--424.

\bibitem{Wil26} R.~Wilms, \emph{A uniform lower bound for the Zhang--Kawazumi invariant and applications
to the Bogomolov conjecture}, preprint, arXiv:2609.35736 (2026).

\bibitem{YYZ26} J.~Yu, X.~Yuan, and S.~Zhou, \emph{Quantitativity on the number of rational points in the
Mordell conjecture}, preprint, arXiv:2602.01820 (2026).

\bibitem{Zha93} S.~Zhang, \emph{Admissible pairing on a curve}, Invent.\ Math.\ \textbf{112} (1993),
171--193.

\bibitem{Zha95} S.~Zhang, \emph{Positive line bundles on arithmetic varieties}, J.\ Amer.\ Math.\ Soc.\
\textbf{8} (1995), 187--221.

\bibitem{Zha98} S.-W.~Zhang, \emph{Equidistribution of small points on abelian varieties}, Ann.\ of Math.\
(2) \textbf{147} (1998), 159--165.

\bibitem{Zha10} S.-W.~Zhang, \emph{Gross--Schoen cycles and dualising sheaves}, Invent.\ Math.\
\textbf{179} (2010), 1--73.

\end{thebibliography}
\end{document}